\documentclass[10pt, reqno]{amsart}                
\usepackage{indentfirst}       
\usepackage{amsmath,amssymb,latexsym,esint,cite,mathrsfs}
\usepackage{verbatim,wasysym} 
\usepackage[left=2.4cm,right=2.4cm,top=2.6cm,bottom=2.6cm]{geometry}
\usepackage{tikz,enumitem,graphicx, subfig, microtype, color}
\usepackage{epic,eepic}
\usepackage[colorlinks=true,urlcolor=blue,    citecolor=red,linkcolor=blue,
linktocpage,pdfpagelabels,  bookmarksnumbered,bookmarksopen]{hyperref}
\usepackage[hyperpageref]{backref}
\usepackage[english]{babel}
\usepackage{refcheck}
\usepackage{nicefrac}
\numberwithin{equation}{section}    
\newtheorem{thm}{Theorem}[section] 
\newtheorem{lem}[thm]{Lemma}

\newtheorem{Prop}[thm]{Proposition}
\newtheorem{Def}[thm]{Definition}
\newtheorem{Rem}[thm]{Remark}

\newcommand*{\dif}{\,\mathrm{d}}
\newcommand{\intrn}{\int_{\mathbb{R}^N}}
\newcommand{\Ga}{\Gamma}
\newcommand{\ga}{\gamma}
\def\r{\mathbb{R}}

\definecolor{proofblue}{RGB}{0,0,0}

\newcommand{\va}{\varepsilon}
\newcommand{\var}{\varphi}
\newcommand{\Om}{\Omega}

\makeatletter

\newcommand{\Rmnum}[1]{\expandafter\@slowromancap\romannumeral #1@}
\makeatother
   
\begin{document}
\title[Infinitely many multibump normalized solutions]{Infinitely many multibump normalized solutions of the Choquard equation with a periodic potential}      
   
\author[Q.\ Liu ]{\large $\mathrm{Quan~Liu}$$^{\ast}$}
\address{Quan Liu \newline\indent Department of Mathematics, Gannan Normal University, \newline\indent
	Ganzhou, Jiangxi, 341000, People's Republic of China}
\email{quan\_liu@gnnu.edu.cn}

\thanks{Corresponding author: Quan Liu ({\tt quan\_liu@gnnu.edu.cn})}
        
   
\begin{abstract} 
We investigate normalized multibump solutions of a Choquard equation on $\mathbb{R}^N$, $N\geq3$, with a positive periodic potential and a general subcritical Sobolev nonlinearity.
For a fixed number $n\geq 2$ of bumps, we start from a fully non-degenerate single-bump solution and place its translates at lattice sites whose mutual distances tend to infinity.
Such configurations admit arbitrarily large relative displacements at fixed total mass, provided the squared norms of the $n$ profiles add up to the prescribed squared norm.
We establish Br\'ezis--Lieb splitting for the nonlocal energy and its first two derivatives.
The Hessian estimate controls the interaction between distant bumps in the linearized equation.
Under the mass-matching condition, the resulting contraction argument gives a locally unique correction of the sum of translates and a common Lagrange multiplier converging to the single-bump multiplier.
For a single bump of finite constrained Morse index $m$, the index calculation gives either $nm$ or $nm+n-1$, according to the sign of a scalar determined by the single-bump linearization.
      
\end{abstract}   

\maketitle
%
\setlength{\parindent}{2em}     

\section{Introduction and Main Results} 

In recent years, a large and still increasing body of work has been devoted to the investigation of the time-dependent nonlinear Choquard equation
\begin{equation}\label{New1}
\mathrm{i}\dfrac{\partial \Psi}{\partial t}=-\Delta_x \Psi+V(x)\Psi-(I_{\mu}\ast F(|\Psi|))f(\Psi)\quad \text{in}\quad \r^N\times\r,
\end{equation}
where $\mu\in (0,N)$, $F(s)=\int_{0}^{s}f(\tau)\mathrm{d}\tau$, $\ast$ denotes  convolution on $\mathbb{R}^N$, and $I_{\mu}(x)$ is the Riesz potential (see \cite{Riesz49}) defined by
\[I_{\mu }(x)=\dfrac{C_{N,\mu}}{|x|^{N-\mu}}=\dfrac{\Ga(\frac{N-\mu}{2})}{\Ga(\frac{\mu}{2})\pi^{\frac{N}{2} }2^{\mu}|x|^{N-\mu}},\  x\in\r^N\setminus\{0\}.\]
Here, $\Ga$ is the gamma function. $\Psi=\Psi(x,t)$ is the complex-valued wave function whose modulus squared yields the probability density of particle localization in space-time coordinates $(x,t)$. Hence, the following \textit{normalization condition} arises naturally:
\begin{equation}\label{New2}
	\intrn |\Psi(x,t)|^2\dif x=\intrn |\Psi(x,0)|^2\dif x=1
\end{equation}
for any $t\in \mathbb{R}$.
This model was introduced by Pekar (1954) to describe the quantum theory of the stationary polaron \cite{Pekar}. It was later applied by Choquard and Lieb (1977) to the Hartree--Fock theory of the one-component plasma \cite{Lieb76}. Jones \cite{Jones1,Jones2} and Penrose \cite{Penrose} used Eq. \eqref{New1} as a model for self-gravitating matter. Independently, Moroz, Penrose, and Tod \cite{MPT} introduced the same equation to describe a particle moving in its own gravitational field. In this context, Eq. \eqref{New1} is also known as the Schr\"odinger–Newton equation.
For more physical background on Eq.\,\eqref{New1}, we refer the reader to \cite{Franklin2015,MV2017,BF} and the references therein. Due to the physical significance of Eq.\,\eqref{New1}, many researchers have investigated the existence and properties of its solutions under the normalization condition \eqref{New2}.
In mathematics, the normalization condition is typically written as 
\[\|\Psi(x,t)\|_{L^2(\r^N)}=\rho,\]
where $\rho>0$ is prescribed. The standing waves for Eq.\,\eqref{New1} are solutions of the form $\Psi(x,t)=e^{-\mathrm{i}\lambda t}u(x)$. Clearly, such a standing wave satisfies Eqs.\,\eqref{New1} and \eqref{New2} if and only if a pair $(u,\lambda)$ solves the following constrained Choquard problem
\begin{align}\label{eq1}
\left\{\begin{array}{ll}
-\Delta u+(V(x)+\lambda)u=\left( I_{\mu}\ast F(u)\right)f(u)\\
\int_{\mathbb{R}^{N}}|u(x)|^{2}\dif x=\rho^2,
\end{array} \right.
\end{align}
where $\lambda$ appears as a Lagrange multiplier. A number of recent mathematical works on the existence and qualitative properties of solutions have revealed interesting features of Eq.\,\eqref{eq1}.
The autonomous power equation
\[
   -\Delta u+u=(I_\mu\ast |u|^p)|u|^{p-2}u
\]
provides a point of reference. In the three-dimensional Newtonian case, Lieb \cite{Lieb76} proved uniqueness up to translation of the minimizing profile for $p=2$, and Xiang \cite{UXiang} proved nondegeneracy modulo translations for $p>2$ close to $2$. For the Riesz kernel, the existence, symmetry and decay of ground states are known throughout the subcritical range $(N+\mu)/N<p<(N+\mu)/(N-2)$ \cite{UPower}. Recently, the Choquard equation with general nonlinearity has been widely studied, particularly regarding the existence, multiplicity, regularity, and other qualitative properties of solutions; see \cite{UGeneral,ULower,CZ,UNodal,UQuadratic,GPS,LTX,WY} and references therein.


Prescribing the norm makes the multiplier part of the problem. This distinction is already visible for a power nonlinearity. 
Under the mass-preserving dilation $u_t(x)=t^{N/2}u(tx)$, the kinetic and interaction energies scale at the same rate when $p=(N+\mu+2)/N$. 
Cazenave and Lions \cite{NCazLions} studied the existence and orbital stability of constrained minimizers in the $L^2-$subcritical. 
Ye \cite{NYe} also identified a mass threshold for minimizers in a trapping potential. 
Luo \cite{Luo} studied the bifurcation of normalized ground state solutions and proved the existence of normalized solutions with minimum energy. Bartsch, Liu and Liu \cite{NBartsch} prove the existence of infinitely many normalized solutions when $V=0$ and $f$ is odd in $u$. 
Cingolani and Tanaka \cite{NCT} investigated the existence of radially symmetric normalized solutions under Berestycki-Lions type conditions on $F$ and with $V=0$. They developed new deformation arguments under a version of the Palais-Smale condition. 
On the other hand, using a minimax procedure and the concentration-compactness principle of P.-L.Lions, Li and Ye \cite{NLiYe} show that, for any $\rho>0$, Eq.\,\eqref{eq1} possesses at least one positive solution under certain conditions on $F$ and the condition $V=0$.
Related work treats critical growth with local perturbations \cite{NYCRS,NLiUpper} and the influence of an external potential \cite{NLXZ,NLongFeng}.

In several constructions of multipeak states, the coefficients help determine where the peaks form. Examples include semiclassical Choquard equations \cite{UWeiWinter,USemi,UMultipeak} and equations with a deepening potential well \cite{UWell}. 
At prescribed mass, Guo, Luo, Wang and Yang \cite{NGLWY} proved the existence and local uniqueness of peak solutions for a Schr\"dinger–Newton system by using a finite-dimensional reduction method.
Zhang obtained normalized multibump solutions near separate local maximum sets of the nonlinear coefficient \cite{NPZhang}. Zhang, Yao and Chen treated a weighted power nonlinearity in a range that includes sublinear growth \cite{NZYC}.

In this paper, we focus on the effect of periodicity on the normalized problem \eqref{eq1}. Here the potential $V$ and the mass $\rho$ are fixed, and the separation between lattice sites is the parameter. Clearly, by translation invariance, integer translates of a standing wave satisfy the same equation with the same multiplier. Ackermann's work on periodic nonlocal equations includes a superposition principle for separated translates \cite{UPeriod,USuperposition}. 
For a local periodic Schr\"odinger equation, Ackermann and Weth constructed normalized multibump states from a fully non-degenerate profile and computed their constrained Morse indices \cite{NACKW}. Periodic Choquard equations have also been studied in a spectral gap \cite{UPeriodicGap} and at upper critical growth \cite{UCriticalBumps}.

Motivated by the above works, a natural question arises: can we choose $n$ lattice sites in advance, place at them $n$ copies of such a wave, and find a solution with prescribed mass close to their sum?
We take their treatment of the mass constraint as our starting point.
The lattice symmetry allows us to move each copy, but the convolution in \eqref{eq1} couples every pair of peaks, however far apart they lie. For the Choquard equation \eqref{eq1} the additional estimate concerns the interaction between different peaks in the second variation. Both the construction of the normalized state and the count of its negative directions depend on this estimate.

Throughout, $N\geq 3$, $\mu\in ((N-4)_+,N)$, and $\rho>0$ is prescribed. Before we state our main results, we give the following assumptions on $V:\mathbb{R}^N\to\mathbb{R}$.
\begin{itemize}
	\item[$(V_{1})$]There are constants $V^{+}>V_{-}>0$ such that 
	\[0<V_{-}\leq V(x)\leq V^{+}<\infty,\, \ \ x\in \r^N;\]
	\item[$(V_{2})$] $V$ is 1-periodic in each of the coordinates $x_1,x_2,\cdots,x_N$.
\end{itemize}
By $(V_1)$, $-\Delta+V$ is self-adjoint on $L^2(\mathbb{R}^N)$ with domain $H^2(\mathbb{R}^N)$, and $\ga:=\inf\sigma(-\Delta+V)>0$. In the spirit of Berestycki and Lions \cite{Berestycki}, we assume that the nonlinearity $f$ and its primitive $F$ satisfy the following growth condition:
\begin{itemize}
		\item[($f_{1}$)] $f\in C^{1}(\r,\r ),  f(s)=o(s) \text{\;as\;} s\to 0, \text{\;and\;}|f^\prime(s)|=o(|s|^{\frac{\mu-N+4}{N-2}})$ as $|s|\to\infty$;
		\item[($f_{2}$)] there exists $C>0$ such that for all $s\in\r$,
		\[\left | sf(s)  \right | \leq C\left ( \left | s \right |^{\frac{N+\mu}{N} } +\left | s \right |^{\frac{N+\mu}{N-2} }  \right ),\]
		and $F:s\mapsto \int_{0}^{s} f(t)\mathrm{d}t $ is subcritical:
		\[\lim_{|s| \to 0} \dfrac{F(s)}{\left | s \right |^{\frac{N+\mu}{N}}} =0 \qquad \text{and} \qquad \lim_{|s |\to \infty} \dfrac{F(s)}{\left | s \right |^{\frac{N+\mu}{N-2}}} =0.\]
\end{itemize}

Next, we introduce the notation used in the variational formulation throughout this paper. For $p\in [1,+\infty]$, we use the notation $\|\cdot\|_{L^p(\r^N)}$ for the standard $L^p(\mathbb{R}^N)$ norm. We write $(\cdot,\cdot)_2$ for the standard $L^2(\mathbb{R}^N)$ inner product.
We shall work in the space $H^1(\mathbb{R}^N)$ endowed with the inner product
\begin{equation}\label{eq2}
	\left\langle u,v \right\rangle:=\intrn (\nabla u\cdot \nabla v+V(x)uv)\dif x,
\end{equation}
where $u,\;v\in H^1(\mathbb{R}^N).$ The associated norm is denoted by $\|\cdot\|$, which is equivalent to the standard norm on $H^1(\mathbb{R}^N)$. We denote by $H^{-1}(\mathbb{R}^N)$ the dual space of $H^1(\mathbb{R}^N)$. In other words, $h$ belongs to $H^{-1}(\mathbb{R}^N)$ provided $h$ is a bounded linear functional on $H^1(\mathbb{R}^N)$. 
Clearly, we have $H^1(\mathbb{R}^N)\subset L^2(\mathbb{R}^N)\subset H^{-1}(\mathbb{R}^N)$. The space of bounded linear operators from $H^1(\mathbb{R}^N)$ to $H^1(\mathbb{R}^N)$ is denoted by $\mathbb{L}(H^1(\mathbb{R}^N))$.
We write $\left\langle \cdot,\cdot\right\rangle_{\ast} $ to denote the pairing between $H^{-1}(\mathbb{R}^N)$ and $H^1(\mathbb{R}^N)$. Set $\mathcal{L}=(-\Delta +V)^{-1}$. For $ u\in H^1(\mathbb{R}^N)$ and $v\in H^1(\mathbb{R}^N)$, we find 
\begin{equation}\label{eq3}
	\left\langle u,v\right\rangle =\left(\mathcal{L}^{-\frac{1}{2}}u, \mathcal{L}^{-\frac{1}{2}}v\right)_2,\qquad
	 \left\langle \mathcal{L}u,v\right\rangle=\left(u,v \right)_2.  
\end{equation}
In fact, combining \eqref{eq2} with the divergence theorem, we have
\begin{align*}
	\left\langle u,v\right\rangle&=\intrn \left(-\Delta +V \right)uv\dif x=\intrn \mathcal{L}^{-\frac{1}{2}}u\cdot \mathcal{L}^{-\frac{1}{2}}v\dif x=\left(\mathcal{L}^{-\frac{1}{2}}u, \mathcal{L}^{-\frac{1}{2}}v\right)_2.
\end{align*}
Therefore, 
\begin{align*}
	\left\langle \mathcal{L}u,v\right\rangle=\left(\mathcal{L}^{-\frac{1}{2}}\mathcal{L}u,\mathcal{L}^{-\frac{1}{2}}v \right)_2=\intrn\mathcal{L}^{\frac{1}{2}}u\cdot \mathcal{L}^{-\frac{1}{2}}v\dif x =\left(u,v \right)_2. 
\end{align*}
The notation $M^\bot$ always denotes the orthogonal complement of $M$ in $H^1(\r^N)$ with respect to the inner product $\left\langle \cdot,\cdot\right\rangle$, where $M$ is a subspace of $H^1(\r^N)$. More precisely,
\[M^\bot:=\left\lbrace u\in H^1(\r^N): \intrn (\nabla u\cdot \nabla z+V(x)uz)\dif x=0,\quad \text{for all}\quad z\in M\right\rbrace.\]
$S_\rho$ denotes the $L^2-$ sphere in $H^{1}(\mathbb{R}^N)$. More precisely,
\begin{equation*}
S_{\rho}:=\left\lbrace u\in H^{1}(\mathbb{R}^N): \int_{\mathbb{R}^N}|u(x)|^2\dif x=\rho^2\right\rbrace.
\end{equation*}
The tangent space of $S_{\rho}$ at $u$ is defined by
 \begin{equation}\label{eq6}
 T_uS_{\rho}:=\left\lbrace  v\in H^{1}(\mathbb{R}^N): \intrn uv\dif x=0 \right\rbrace.
 \end{equation}
 Combining \eqref{eq3} and \eqref{eq6}, we have
 \begin{equation*}
 	 T_uS_{\rho}=\left\lbrace  v\in H^{1}(\mathbb{R}^N): \intrn uv\dif x=0 \right\rbrace=\left\lbrace  v\in H^{1}(\mathbb{R}^N): \left\langle  \mathcal{L}u,v \right\rangle=0  \right\rbrace.
 \end{equation*}
 For $z\in H^1(\mathbb{R}^N)$ and $u\in S_\rho$, $P_uz$ denotes the orthogonal projection of $z$ in $H^1(\mathbb{R}^N)$ onto the tangent space  $T_uS_{\rho}$. Thus,
 \begin{equation*}
 z=\left(z,\dfrac{u}{|u|_{2}} \right)_ 2\dfrac{u}{|u|_{2}}\oplus P_uz 
 =\dfrac{(z,u)_2}{\rho^2} u\oplus P_uz.
 \end{equation*}
 The calculations above imply that 
 \begin{equation}\label{eq8}
 P_uz=z-\dfrac{(z,u)_2}{\rho^2} u\in T_uS_{\rho}.
 \end{equation}
 Define the functional $I:H^1(\mathbb{R}^N)\to \mathbb{R}$ by
 \begin{equation}\label{eq9}
    I(u):=\dfrac{1}{2}\|u\|^2-J(u),
 \end{equation}
 where 
 \begin{equation}\label{eq17}
    J(u):=\dfrac{1}{2}\int_{\r^{N}} \left( I_{\mu}\ast F(u)\right)F(u)\dif x=\dfrac{1}{2}\int_{\r^{N}} \int_{\r^{N}}\dfrac{C_{N,\mu}F(u(y))}{|x-y|^{N-\mu}} F(u(x))\mathrm{d}y\mathrm{d}x.
 \end{equation}
Let $I\left|_{S_\rho}\right.:S_\rho\to \mathbb{R}$ denote the restriction of $I$ to $S_\rho$. Thus, $I\left|_{S_\rho}\right.(u)=I(u)$ for all $u\in S_\rho$.
 The differential of $I\left|_{S_\rho}\right.$ at $u\in S_\rho$ is given by
 \begin{equation}\label{eq11}
 \left\langle (I\left|_{S_\rho})^\prime\right.(u), v\right\rangle_{\ast} :=\left\langle I^\prime(u),v\right\rangle_{\ast}=\left\langle\nabla I(u),v \right\rangle  \quad \text{for all}\quad v\in T_uS_\rho,
 \end{equation}
 and its norm is 
 \begin{equation*}
 \||(I\left|_{S_\rho}\right.)^\prime(u)\||:=\sup \left\lbrace |\left\langle (I\left|_{S_\rho}\right.)^\prime(u), v\right\rangle_{\ast} | :v\in T_uS_\rho, \|v\|\leq 1\right\rbrace ,
 \end{equation*}
 where $I^\prime:H^1(\mathbb{R}^N)\to H^{-1}(\mathbb{R}^N)$ denotes the derivative of $I$ and $\nabla I:H^1(\mathbb{R}^N)\to H^1(\mathbb{R}^N)$ denotes the gradient with respect to the inner product $\left\langle \cdot,\cdot\right\rangle $ defined in \eqref{eq2}.
 A point $u\in S_\rho$ is called a critical point of $I\left|_{S_\rho}\right. $ if $\left\langle( I\left|_{S_\rho}\right.)^\prime(u), v\right\rangle_{\ast}=0$ for all $v\in T_uS_\rho.$
 
 For $u\in S_\rho$ and $z\in H^1(\r^N)$, it follows from \eqref{eq8}, \eqref{eq11} and \eqref{eq3} that
 \begin{equation}\label{eq13}	
 \left\langle (I\left|_{S_\rho}\right.)^\prime(u),	P_uz\right\rangle_{\ast}=\left\langle I^\prime(u),P_uz \right\rangle_{\ast}=\left\langle I^\prime(u),z \right\rangle_{\ast}-\dfrac{\left\langle  I^\prime(u),u\right\rangle_{\ast}}{\rho^2}(u,z)_2 =\left\langle \nabla I(u)+\lambda\mathcal{L}u,z\right\rangle,  
 \end{equation}
 where
 \[\lambda:=\lambda_{u,\rho}= -\dfrac{\left\langle  I^\prime(u),u\right\rangle_\ast}{\rho^2}.\]
 Thus, by \eqref{eq13}, if $u$ is a critical point of $I\left|_{S_\rho}\right.$, there exists a Lagrange multiplier $\lambda\in\mathbb{R}$ such that 
 \begin{equation}\label{eq14}
 	\nabla I(u)=-\lambda\mathcal{L}u
 \end{equation}
and the pair $(u,\lambda)\in \mathbf{E}:=H^1(\mathbb{R}^N)\times\mathbb{R}$ is a weak solution of Eq.\eqref{eq1}. Moreover, the Hessian of $I\left|_{S_\rho} \right.$ at $u\in S_\rho$ is a quadratic form on $T_uS_{\rho}\times T_uS_{\rho} $ given by
\begin{equation}\label{eq15}
(I\left|_{S_\rho}\right.)^{\prime\prime}(u)\left[v,w \right] =\left\langle \mathrm{D}^2I(u)v,w\right\rangle+\lambda\left\langle \mathcal{L}v,w\right\rangle,  
\end{equation}
where $v,w\in T_uS_{\rho}$ and $\mathrm{D}^2I(u)$ stands for the derivative of the gradient of $I$ at $u$. Indeed, from \eqref{eq9}, \eqref{eq11} and \eqref{eq6}, we see that
\begin{align*}
	 \left\langle (I\left|_{S_\rho}\right.)^\prime(u), v\right\rangle_{\ast} 
     &=\intrn \nabla u\cdot \nabla v+V(x)uv\dif x-\intrn \left( I_{\mu}\ast F(u)\right)f(u)v\dif x+\lambda \intrn uv\dif x \nonumber\\
     &=\intrn \nabla u\cdot \nabla v+\left[V(x)+\lambda \right]uv\dif x-\intrn \left( I_{\mu}\ast F(u)\right)f(u)v\dif x 
\end{align*}
 and 
\begin{align*}
	(I\left|_{S_\rho}\right.)^{\prime\prime}(u)\left[v,w \right] &
    =\left\langle v,w \right\rangle
    -\intrn \left( I_{\mu}\ast (f(u)w)\right)f(u)v\dif x-\intrn \left(I_{\mu}\ast F(u) \right)f^\prime (u)vw \dif x+\lambda \intrn vw\dif x\\
	&=\left\langle I^{\prime\prime}(u)v,w\right\rangle_{\ast}+\lambda(v,w)_2\\
	&=\left\langle \mathrm{D}^2I(u)v,w\right\rangle+\lambda\left\langle \mathcal{L}v,w\right\rangle\\
	&=\left\langle (\mathrm{D}^2I(u)+\lambda \mathcal{L})v, w\right\rangle.
\end{align*}
This is precisely \eqref{eq15}. 

Finally, in order to better present our results, we briefly recall some notions concerning critical points of the functional $I$.

\begin{Def}\label{def1}
	Let $P\in \mathbb{L}(H^1(\mathbb{R}^N), T_uS_{\rho})$ denote the orthogonal projection with respect to the inner product  $\left\langle \cdot,\cdot\right\rangle$. Assume $u\in H^1(\mathbb{R}^N)$ is a critical point of $I\left|_{S_\rho}\right.$ with Lagrange multiplier $\lambda$. 
	Let $B:=\mathrm{D}^2I(u)+\lambda\mathcal{L}$ denote the free Hessian operator. 
	We say that $u$ is a non-degenerate critical point of $I\left|_{S_\rho}\right.$ with Lagrange multiplier $\lambda$ if $PB\left|_{ T_uS_{\rho}}\right.$ is an isomorphism of $ T_uS_{\rho}$. 
	Furthermore, $u$ is called a freely non-degenerate critical point of $I\left|_{S_\rho}\right.$ with Lagrange multiplier $\lambda$ if $B$ is an isomorphism of $H^1(\r^N)$. In this case, we set $z_u:=B^{-1}\mathcal{L}u\in H^1(\r^N)$. 
	Moreover, $u$ is called a fully non-degenerate critical point of $I\left|_{S_\rho}\right.$ with Lagrange multiplier $\lambda$ if $(u,z_u)_2\neq 0$.
\end{Def}

\begin{Def}\label{def2}
	Let $u\in H^1(\mathbb{R}^N)$ be a critical point of $I\left|_{S_\rho}\right.$ with Lagrange multiplier $\lambda$. The Morse index of $u$ is defined by 
	\begin{equation*}
		\emph{Index} (u):=\sup\left\{\dim Z : Z \text{ is a subspace of }T_uS_\rho \;\text{such that}\left \langle Bv,v \right \rangle <0 \;\text{for all }v\in Z\setminus\{0\}\right\}.
	\end{equation*} 
	The free Morse index of $u$ is defined by 
	\begin{equation*}
		\emph{Index}_{f} (u):=\sup\left\{\dim Z : Z \text{ is a subspace of }H^1(\r^N) \;\text{such that}\left \langle Bv,v \right \rangle <0 \;\text{for all }v\in Z\setminus\{0\}\right\}.
	\end{equation*} 
	If no such maximal dimension exists, we set $\emph{Index} (u)=+\infty$ and $\emph{Index}_{f} (u)=+\infty$.
\end{Def}
 
For $u:\mathbb{R}^N\to\mathbb{R}$ and $x_0\in \mathbb{R}^N$, define $T_{x_0}u:\mathbb{R}^N\to\mathbb{R}$ by $T_{x_0}u(x):=u(x-x_0)$. That is, $T_{x_0}u$ is $u$ translated by $x_0$. Therefore, it follows from $(V_2)$ and \eqref{eq2} that 
\begin{equation}\label{eq4}
\left\langle T_au,T_av\right\rangle =\left\langle u,v \right\rangle
\end{equation}
for all $u, v\in H^1(\mathbb{R}^N)$ and $a\in \mathbb{Z}^N$.
Let $n\in \mathbb{N}$ be the fixed number of bumps, and let $a=(a^1,a^2,\cdots,a^n)\in (\mathbb{Z}^N)^n$ be an $n$-tuple of elements from $ \mathbb{Z}^N$. Define  
\[d(a):=\min_{i\neq j}|a^i-a^j|, \]
where $i, j\in \{1,2,\cdots,n\}$. 
Fix $n\geq2$ and let $\bar{u}$ be a single-bump solution with multiplier $\bar\lambda$. For $a_k^i\in\mathbb{Z}^N$, write $v_k=\sum_{i=1}^nT_{a_k^i}\bar{u}$. If $|a_k^i-a_k^j|\to\infty$ for $i\ne j$, the mixed $L^2$ inner products tend to zero. Hence
\[
\|v_k\|_{L^2(\r^N)}^2=n\|\bar u\|_{L^2(\r^N)}^2+o(1).
\]
A solution of norm $\rho$ can therefore approach $v_k$ only if $\|\bar u\|_{L^2(\r^N)}=\rho/\sqrt n$. Theorem~\ref{thm1} starts from a fully non-degenerate profile of precisely this norm. The relative positions of its translates can then vary through infinitely many configurations, up to a common lattice translation, with $n$ and $\rho$ fixed.

\begin{thm}\label{thm1}
	Fix $n\in \mathbb{N}\; (n\geq 2)$. Assume that $(f_1), (f_2), (V_1),$ and $(V_2)$ are satisfied. Suppose $\bar{u}$ is a fully non-degenerate critical point of $I\left|_{S_{\rho/\sqrt{n}}}\right.$ with Lagrange multiplier $\bar{\lambda}$. Let $\{a_k\}_{k=1}^{\infty}\subset (\mathbb{Z}^N)^n $ be a sequence such that $d(a_k)\to \infty $ as $k\to\infty$. Then there exists $k_0\in\mathbb{N}$ such that, for every $k\geq k_0$, Eq.~\eqref{eq1} admits a weak solution $(u_k,\lambda_k)\in \mathbf{E}$. Moreover, we have 
	\begin{equation}\label{eq18}
		\left\| u_k-\sum_{i=1}^{n}T_{a_k^i}\bar{u}\right\| \to 0\quad\text{and}\quad |\lambda_k-\bar{\lambda}|\to 0\quad \text{as}\quad k\to\infty,
	\end{equation}
	and these weak solutions are uniquely determined by \eqref{eq18}. Furthermore, if $\bar{u}>0$, $f(\bar{u})\geq 0$, and $f(\bar{u})\not\equiv 0$, we have $u_k>0$ for all sufficiently large $k$.  
\end{thm}
Theorem~\ref{thm1} gives a critical point $u_k$ near each prescribed configuration of peaks. Is $u_k$ itself fully non-degenerate? If the constrained Morse index of $\bar u$ is finite, how does it change when all $n$ bumps share one mass constraint? Theorem~\ref{thm2} answers these questions. Its last assertion requires the additional assumption

$(f_{3})$ The map $s \mapsto \frac{f(s)}{|s|}$ is increasing on $\r\setminus\{0\}$ and $f(s)s>0$ for all $s\neq 0$.

\begin{thm}\label{thm2}
	Under the hypotheses of Theorem \ref{thm1}, if $\emph{Index} (\bar{u})\neq+\infty$, then, for $k$ large enough, the following assertions hold.
	\begin{itemize}
		\item[$\emph{(\Rmnum{1})}$] Each $u_k$ is a fully non-degenerate critical point
		of $I\left|_{S_\rho}\right.$ with Lagrange multiplier $\lambda_k$.
		\item[$\emph{(\Rmnum{2})}$] The Morse index of $u_k$ satisfies
		\begin{equation}\label{eq19}
		\emph{Index}(u_k)=\begin{cases}
		n\emph{Index}(\bar{u})+n-1& \text{if}\; (\bar{u},z_{\bar{u}})_2<0\\
		n\emph{Index}(\bar{u})& \text{if}\; (\bar{u},z_{\bar{u}})_2>0,
		\end{cases}
		\end{equation}
		where $z_{\bar{u}}$ is defined in Definition \ref{def1} with $u=\bar{u}$.
		\item[$\emph{(\Rmnum{3})}$] If, in addition, $(f_3)$ holds, then, for all sufficiently large $k$, we have $\emph{Index}(u_k)\geq 1$.
	\end{itemize}  
\end{thm}

The proof of Theorem~\ref{thm1} starts with $v_k=\sum_{i=1}^n T_{a_k^i}\bar{u}$ at the single-bump multiplier $\bar\lambda$. Each $T_{a_k^i}\bar{u}$ solves the stationary equation, and $\|v_k\|_{L^2(\r^N)}^2\to\rho^2$. To correct the sum, we need a uniform bound for the inverse of the equation linearized together with the mass constraint. Even functions with disjoint supports interact through the Riesz kernel. The energy and first-variation estimates use Br\'ezis--Lieb splitting \cite{BL,Ackermann}, as in related estimates of Cassani and Zhang \cite{CZ}. The additional estimate we prove in Lemma \ref{lem2} is the operator-norm limit
\[
  \left\|\mathrm{D}^2J(v_k)-\sum_{i=1}^n\mathrm{D}^2J(T_{a_k^i}\bar{u})\right\|_{\mathbb{L}(H^1(\mathbb{R}^N))}\longrightarrow0.
\]
Here both terms in the second variation matter. One pairs $I_\mu\ast(f(u)\phi)$ with $f(u)\psi$, while the other pairs $I_\mu\ast F(u)$ with $f'(u)\phi\psi$. We estimate the contributions of distinct peaks uniformly for $\phi$ and $\psi$ in the unit ball of $H^1$. If the linearization failed to admit a uniformly bounded inverse, we could find unit vectors on which it tends to zero. We translate these vectors back to each peak and pass to weak limits. If $\theta$ is the limiting variation of the multiplier, the mass equation gives $n(\bar u,z_{\bar u})_{2}\theta=0$. Full nondegeneracy forces $\theta=0$, and the single-bump linearization then rules out a nonzero profile at any peak. Controlling the remainder gives the uniform inverse bound. A contraction in $(u,\lambda)$ now yields the locally unique solution in \eqref{eq18}. Under the sign assumptions of the theorem, an estimate on the negative part followed by the strong maximum principle gives positivity.

For Theorem~\ref{thm2}, the first issue is whether the interaction creates negative directions in addition to those carried by the individual peaks. Let $M$ be the negative spectral subspace of the free Hessian at $\bar u$. For large $k$ the free Hessian at $u_k$ is negative on the sum of the $n$ translates of $M$. To prove that this accounts for its entire index, we take unit vectors in the orthogonal complement, translate them back to the individual peaks, and separate their weak limits from the remainder. The second-variation estimate above controls this remainder and yields a uniform positive lower bound on the complement. Thus the free Hessian stays invertible, and its index is $n$ times the single-bump free index.

It remains to restrict the Hessian to the tangent space of the mass sphere. We show that $(u_k,z_{u_k})_2\to n(\bar u,z_{\bar u})_2\ne0$, which gives full nondegeneracy and preserves the sign that determines the constrained index. Write $m=\text{Index}(\bar u)$. If the sign of $(\bar{u},z_{\bar{u}})_2$ is negative, the mass constraint removes one negative direction from each isolated bump, whereas the assembled solution is subject to just one constraint. Its index is consequently $n(m+1)-1$. If the sign of $(\bar{u},z_{\bar{u}})_2$ is positive, restriction to the sphere leaves all $nm$ negative directions. Under $(f_3)$ the single-bump profile itself gives a negative direction for the free Hessian, so at least one negative direction survives at the normalized multibump state.

The paper is organized as follows. Section 2 gives the splitting lemma and the relation between the free and constrained Morse indices. Section 3 constructs the solutions of Theorem~\ref{thm1} and proves their local uniqueness and, under the sign assumptions, their positivity. Section 4 proves Theorem \ref{thm2}. The proof of the splitting lemma is given in Appendix A.

\section{Some preliminary results} 

 Let $\mathbf{E}$ be equipped with the natural inner product
$$\left\langle (u,s),(v,t)\right\rangle_{\mathbf{E}} :=\left\langle u,v\right\rangle +st$$
and the corresponding norm 
$$\| (u,s)\|_{\mathbf{E}} :=\sqrt{\|u\|^2+|s|^2},$$
where $u,v\in H^1(\mathbb{R}^N)$ and $s,t\in \mathbb{R}$. Define the functional $\Phi_\rho: \mathbf{E}\to \r$ by 
\begin{equation}\label{eq46}
\Phi_\rho(u,\lambda):=I(u)+\dfrac{\lambda}{2}\left(\|u\|_{L^2(\r^N)}^2-\rho^2 \right). 
\end{equation}
Clearly, by \eqref{eq3}, we have
\begin{equation*}
\Phi_\rho(u,\lambda)=I(u)+\dfrac{\lambda}{2}\left(\left\langle \mathcal{L}u,u\right\rangle -\rho^2 \right). 
\end{equation*}
The Fr\'echet derivative of the functional 
$\Phi_\rho$ is $\Phi^{\prime}_\rho: \mathbf{E}\to \mathbf{E}^{-1}$. Moreover, for any $(u,\lambda)\in \mathbf{E}$, the Riesz representation theorem gives
\begin{equation}\label{eq24}
\Phi^{\prime}_\rho(u,\lambda)
=\nabla \Phi_\rho(u,\lambda)=\left(\nabla I(u)+\lambda \mathcal{L}u,\dfrac{1}{2}\left( \|u\|_{L^2(\r^N)}^2-\rho^2\right) \right).
\end{equation}
In fact, for any $(v,\mu)\in \mathbf{E}$, we have
\begin{align*}
\left\langle\nabla \Phi_\rho(u,\lambda),(v,\mu) \right\rangle
&=\left\langle \nabla I(u),v \right\rangle+\lambda (u,v)_2+\dfrac{\mu}{2}\left(\|u\|_{L^2(\r^N)}^2-\rho^2\right)\\
&=\left\langle \nabla I(u),v \right\rangle+\lambda \left\langle \mathcal{L}u,v\right\rangle+\dfrac{\mu}{2}\left(\|u\|_{L^2(\r^N)}^2-\rho^2 \right)\\
&=\left\langle\nabla I(u)+\lambda\mathcal{L}u,v \right\rangle +\dfrac{\mu}{2}\left(\|u\|_{L^2(\r^N)}^2-\rho^2 \right)\\
&=\left\langle \left( \nabla I(u)+\lambda \mathcal{L}u,\dfrac{1}{2}\left( \|u\|_{L^2(\r^N)}^2-\rho^2\right)\right) ,(v,\mu)\right\rangle _{\mathbf{E}}.
\end{align*}
This is precisely \eqref{eq24}. Moreover, for any $(\omega,\theta)\in \mathbf{E}$, the Riesz representation theorem gives
\begin{align*}
\Phi^{\prime\prime}_\rho(u,\lambda)\left[(v,\mu), (w,\theta)\right]&
= \left\langle \text{D}^2\Phi_\rho(u,\lambda)(v,\mu), (w,\theta) \right\rangle_{\mathbf{E}}\\
&=\left\langle \text{D}^2I(u)v,w\right\rangle+\lambda \left\langle \mathcal{L}v,w \right\rangle+\mu (u,w)_2+\theta\left\langle \mathcal{L}u,v\right\rangle   \\
&=\left\langle\text{D}^2I(u)v+\lambda\mathcal{L}v+\mu\mathcal{L}u,w \right\rangle+\theta\left\langle \mathcal{L}u,v\right\rangle\\
&=\left\langle \left(\text{D}^2I(u)v+\lambda\mathcal{L}v+\mu\mathcal{L}u,\left\langle \mathcal{L}u,v\right\rangle \right),(w,\theta) \right\rangle_{\mathbf{E}}.
\end{align*}
Thus, by the arbitrariness of $(\omega,\theta)\in \mathbf{E}$, we have
\begin{equation}\label{eq36}
\text{D}^2\Phi_\rho(u,\lambda)(v,\mu)=\left( \text{D}^2I(u)v+\lambda\mathcal{L}v+\mu\mathcal{L}u,\left\langle \mathcal{L}u,v\right\rangle\right). 
\end{equation}

Next, we recall the Hardy--Littlewood--Sobolev inequality.
\begin{lem}[{\cite[Theorem 4.3]{Lieb-Loss}}]\label{lem1}
	Let $p,~q>0$ and $0<\mu<N$ with $\frac{1}{p}+\frac{1}{q}=\frac{N+\mu}{N}$. 
	Let $f\in L^{p}(\mathbb{R}^N)$ and $g\in L^{q} (\mathbb{R}^N)$. Then there exists a sharp constant $C(N,\mu,p,q)>0$, independent of $f$ and $g$, such that
	\begin{equation*}
	\left| \int_{\mathbb{R}^N}\int_{\mathbb{R}^N}\dfrac{f(x)g(y)}{|x-y|^{N-\mu}}\mathrm{d}y\mathrm{d}x\right| \leq C(N,\mu,p,q)\|f\|_{L^p(\r^N)}\|g\|_{L^q(\r^N)}.
	\end{equation*}
\end{lem}
\begin{Rem}\label{rem1}
	By Lemma \ref{lem1} and \eqref{eq17}, $J$ is well defined if $F(u)\in L^{\frac{2N}{N+\mu}}(\r^N)$. From the growth assumptions $(f_1)$ and $(f_2)$ and H\"older's inequality, we know that $F(u)\in L^{\frac{2N}{N+\mu}}(\r^N)$ for any $u\in H^1(\r^N)$. 
\end{Rem}
\begin{Rem}\label{rem2}
	As a consequence of Lemma \ref{lem1}, for any $s\in (1,\frac{N}{\mu})$  and $v\in L^s(\r^N)$, we have $I_\mu\ast v\in L^{\frac{Ns}{N-\mu s}}(\r^N)$. Moreover, $I_\mu\in \mathbb{L}\left(L^s(\r^N), L^{\frac{Ns}{N-\mu s}}(\r^N)\right) $ and 
	\[\|I_\mu\ast v\|_{L^{\frac{Ns}{N-\mu s}}(\r^N)}\leq C(s,N,\mu)\|v\|_{L^{s}(\r^N)}.\]
\end{Rem}
	In order to obtain Br\'ezis--Lieb splitting for the nonlocal term of the functional $I$, we recall that pointwise convergence of a bounded sequence implies weak convergence.
\begin{lem}[{\cite[Proposition 5.4.7]{Willem}}]\label{lem3}
	Let $\Om\subset \r^N$ be a domain, let $p\in (1,+\infty)$, and let $\{u_n\}\subset L^p(\Om)$ satisfy the following conditions:
	\begin{itemize}
		\item[$\emph{(\Rmnum{1})}$] $\sup\limits_{n}\|u_n\|_{L^p(\Om)}<+\infty; $
		\item[$\emph{(\Rmnum{2})}$] $\{u_n\}$ converges almost everywhere to $u$ on $\Om$.
	\end{itemize}  
	Then $u_n\rightharpoonup u$ in $L^p(\Om)$.
\end{lem}

\begin{lem}\label{lem2}
	Suppose that conditions $(f_1)$ and $(f_2)$ hold and that $u_n\rightharpoonup u$ in $H^1(\r^N)$. Then there exists a subsequence of $\{ u_{n}\}$, still denoted by $\{ u_{n}\}$, such that
	\begin{itemize}
		\item[$\emph{(\Rmnum{1})}$] $J(u_n)-J(u_n-u)=J(u)+o_n(1)$;
		\item[$\emph{(\Rmnum{2})}$] $\nabla J(u_n)-\nabla J(u_n-u)=\nabla J(u)+o_n(1)$;
		\item[$\emph{(\Rmnum{3})}$] $\mathrm{D}^2J(u_n)-\mathrm{D}^2J(u_n-u)=\mathrm{D}^2J(u)+o_n(1)$,
	\end{itemize}
where $o_n(1)\to0$ as $n\to\infty$.
Moreover, $J,~\nabla J,$ and $\mathrm{D}^2 J$ are uniformly continuous on bounded subsets of $H^1(\r^N)$.
\end{lem}
The proofs of $\mathrm{(\Rmnum{1})}$ and $\mathrm{(\Rmnum{2})}$ are partly contained in {\cite[Lemma 2.2 and Lemma 2.4]{CZ}}. However, $\mathrm{(\Rmnum{3})}$ is less obvious. For completeness, we provide a full proof of Lemma \ref{lem2} in the Appendix, including a concise proof of $\mathrm{(\Rmnum{1})}$ that differs from the argument in \cite{CZ}.

\begin{Prop}\label{pro1}
	$u$ is a fully non-degenerate critical point of $I\left|_{S_\rho}\right.$ with Lagrange multiplier $\lambda$ if and only if, for any $g\in H^{-1}(\r^N)$, the following equation 
	\[-\Delta v+(V(x)+\lambda)v-J^{\prime \prime}(u)v=g \]
	has a unique weak solution $v_g\in H^{1}(\r^N)$, with $(v_g,u)_2\neq 0$ when $g=u$.
\end{Prop}
\begin{proof}
	Let $u$ be a fully non-degenerate critical point of $I\left|_{S_\rho}\right.$ with Lagrange multiplier $\lambda$. By the definition of a fully non-degenerate critical point, we see that $u$ is a freely non-degenerate critical point of $I\left|_{S_\rho}\right.$ with Lagrange multiplier $\lambda$. Thus $B$ is an isomorphism of $H^1(\r^N)$. For any $\phi\in C_0^{\infty}(\r^N)$, we have 
	\begin{align*}
	(g,\phi)_2&=\intrn \nabla v \nabla \phi+(V(x)+\lambda)v\phi \dif x-\intrn \left( I_{\mu}\ast( f(u)\phi)\right)f(u)v\dif x-\intrn \left(I_{\mu}\ast F(u) \right)f^\prime (u)v\phi\dif x\\
	&=\left\langle Bv,\phi\right\rangle \\
	&=\left\langle\mathcal{L}g,\phi \right\rangle. 
	\end{align*}
	Thus, $\left\langle Bv-\mathcal{L}g,\phi\right\rangle=0.$ So, we have $v=B^{-1}\mathcal{L}g\in H^1(\r^N)$. If $g=u$, we have $(v_u,u)_2\neq 0 $ by the definition of a fully non-degenerate critical point.
	
	Since, for each $g\in H^{-1}(\r^N)$, the equation $-\Delta v+(V(x)+\lambda)v-J^{\prime \prime}(u)v=g$
	has a unique weak solution $v_g\in H^{1}(\r^N)$, we have
	\begin{align*}
	(g,\phi)_2&=\intrn \nabla v_g \nabla \phi+(V(x)+\lambda)v_g\phi \dif x-\intrn \left( I_{\mu}\ast( f(u)\phi)\right)f(u)v_g\dif x-\intrn \left(I_{\mu}\ast F(u) \right)f^\prime (u)v_g\phi\dif x\\
	&=\left\langle Bv_g,\phi\right\rangle \\
	&=\left\langle\mathcal{L}g,\phi \right\rangle. 
	\end{align*}
	Thus, we have $Bv_g=\mathcal{L}g\in H^1(\r^N)$. This means that $u$ is a freely non-degenerate critical point of $I\left|_{S_\rho}\right.$. Taking $g=u$, we obtain $(B^{-1}\mathcal{L}u,u)_2\neq 0$. This means that $u$ is a fully non-degenerate critical point of $I\left|_{S_\rho}\right.$.
\end{proof}

\begin{lem}\label{lem4}
	Assume that $(V_1)$ and $(f_1)-(f_3)$ are satisfied. If $u\in H^1(\r^N)\setminus\{0\}$ solves \eqref{eq14}, then $\left\langle Bu,u \right\rangle <0.$
\end{lem}
\begin{proof}
	Let $\phi\in C_0^\infty(\r^N)$. According to \eqref{eq9} and \eqref{eq3}, 
	we have
	\begin{align*}
	0=\left\langle \nabla I(u), \phi\right\rangle+\lambda\left\langle \mathcal{L}u, \phi\right\rangle=\intrn \nabla u\cdot \nabla \phi+(V(x)+\lambda)u\phi-(I_\mu \ast F(u))f(u)\phi\dif x.
	\end{align*}
	This means that $u\in H^1(\r^N)$ is a weak solution of 
	\[-\Delta u+(V(x)+\lambda)u=\left( I_{\mu}\ast F(u)\right)f(u). \]
	A standard elliptic regularity argument shows that $u(x)\to 0$ as $|x|\to\infty$. Thus, by a direct computation, we obtain 
	\begin{align*}
	\left\langle Bu,u \right\rangle &=\left\langle\mathrm{D}^2I(u)u,u\right\rangle+\lambda\left\langle \mathcal{L}u,u  \right\rangle =\left\langle\mathrm{D}^2I(u)u,u\right\rangle-\left\langle \nabla I(u),u \right\rangle  \\
	&=\intrn (I_\mu\ast F(u))(f(u)u-f^\prime (u)u^2)\dif x-\intrn (I_\mu\ast f(u)u)f(u)u\dif x\\
	&<0,
	\end{align*}
	where the last inequality follows from $(f_3)$.
\end{proof}

\begin{lem}\label{lem5}
	If $u\in H^1(\r^N)$ is a critical point of $I\left|_{S_\rho}\right.$ with Lagrange multiplier $\lambda\in\mathbb{R}$, then $\emph{Index} (u)=\emph{Index}_{f} (u)$ or $\emph{Index} (u)=\emph{Index}_{f} (u)-1$. Moreover, if $u$ is a freely non-degenerate critical point of $I\left|_{S_\rho}\right.$ with Lagrange multiplier $\lambda$ and $\emph{Index} (u)<+\infty$, then 
	\begin{equation}\label{eq23}
	\emph{Index} (u)=\begin{cases}
	\emph{Index}_f(u)& \text{if}\; (u,z_u)_2>0\\
	\emph{Index}_f(u)-1& \text{if}\; (u,z_u)_2<0,
	\end{cases}
	\end{equation}
	where $z_u$ is defined in Definition \ref{def1}.
\end{lem}
\begin{proof}
	Since $T_uS_\rho\subset H^1(\r^N)$, it is clear that $\text{Index} (u)\leq \text{Index}_{f} (u)$. Let $Z \in H^1(\mathbb{R}^N)$ be an $\text{Index}_{f} (u)$-dimensional negative definite subspace. If $Z\subset T_uS_\rho$, then $\text{Index} (u)\geq \text{dim}Z=\text{Index}_{f} (u)$. This implies that $\text{Index} (u)=\text{Index}_{f} (u)$. If $Z\subsetneqq T_uS_\rho$, then $W:=Z\cap T_uS_\rho\neq \emptyset$. Combining $\text{codim}T_uS_\rho=1$ with the dimension formula, we have 
	\[\text{dim}W=\text{dim}(Z\cap T_uS_\rho)\geq \text{dim}Z-1=\text{Index}_{f} (u)-1.\] Since $W \subset T_uS_\rho$ is negative definite, it follows that $\operatorname{Index}(u) \geq \dim W \geq \text{Index}_{f} (u)-1$. Noting that $\text{Index} (u)\leq \text{Index}_{f} (u)$, we complete the proof of the first part. Next, we check \eqref{eq23}. 
	Let $(u,z_u)_2>0$. Since $\text{Index} (u)<+\infty$, there exists a subspace of $T_uS_\rho$ (denoted by $M$) such that $\left\langle B\phi,\phi\right\rangle\geq 0 $ for all $\phi\in M$ and $\text{codim}M=\text{Index}(u)$. Note carefully that $(u,z_u)\neq 0$. We have $z_u\not\in T_uS_{\rho}$. Since $M\subset T_uS_\rho$, it follows that $z_u\not\in M$. Now, we define 
	\[\widetilde{M}:=\text{span}(z_u)\oplus M\subset H^1(\r^N).  \]
	Thus $\text{codim}\widetilde{M}\leq \text{Index} (u)$. Therefore,
	for any $\phi\in\widetilde{M}$, there exist unique elements $\vartheta\in \r$ and $\psi\in M\subset T_uS_\rho$ such that $\phi=\vartheta z_u+\psi$.
	Thus, by a direct computation, we have 
	\begin{align*}
	\left\langle B\phi,\phi\right\rangle&
	=\left\langle \vartheta Bz_u+B\psi,\vartheta z_u+\psi \right\rangle\\
	&= \vartheta^2\left\langle Bz_u,z_u\right\rangle +2\vartheta\left\langle Bz_u,\psi \right\rangle +\left\langle B\psi,\psi \right\rangle \\
	&=\vartheta^2\left\langle BB^{-1}\mathcal{L}u,z_u\right\rangle +2\vartheta\left\langle BB^{-1}\mathcal{L}u,\psi \right\rangle +\left\langle B\psi,\psi \right\rangle \\
	&=\vartheta^2\left\langle \mathcal{L}u,z_u\right\rangle +2\vartheta\left\langle \mathcal{L}u,\psi \right\rangle +\left\langle B\psi,\psi \right\rangle \\
	&=\vartheta^2\left(u,z_u \right)_2+2\vartheta\left(u,\psi \right)_2 +\left\langle B\psi,\psi \right\rangle\\
	&=\vartheta^2\left(u,z_u \right)_2+\left\langle B\psi,\psi \right\rangle\\
	&>\left\langle B\psi,\psi \right\rangle\\
	&\geq 0.
	\end{align*} 
	This means $\text{Index}_f(u)\leq \text{Index}(u).$ Thus, $\text{Index}(u)=\text{Index}_f(u)$ if $(u,z_u)_2>0$.
	Let $(u,z_u)_2<0$. Since $\text{Index} (u)<+\infty$, there exists a subspace of $T_uS_\rho$ (denoted by $M$) such that $\left\langle B\phi,\phi\right\rangle< 0 $ for all $\phi\in M\setminus{\{0\}}$ and $\text{dim}M=\text{Index}(u)$. Note carefully that $(u,z_u)\neq 0$. We have $z_u\not\in T_uS_{\rho}$. Since $M\subset T_uS_\rho$, it follows that $z_u\not\in M$. Now, we define 
	\[\widetilde{M}:=\text{span}(z_u)\oplus M\subset H^1(\r^N).  \]
	Thus $\text{dim}\widetilde{M}=1+\text{Index} (u)$. Therefore, for any $\phi\in\widetilde{M}\setminus{\{0\}}$, there exist unique elements $\vartheta\in \r$ and $\psi\in M\subset T_uS_\rho$ such that $\phi=\vartheta z_u+\psi$. So
	\[	\left\langle B\phi,\phi\right\rangle=\vartheta^2\left(u,z_u \right)_2+\left\langle B\psi,\psi \right\rangle<\left\langle B\psi,\psi \right\rangle< 0. \]
	This means $\text{Index}_f(u)\geq \text{Index}(u)+1.$ Thus, $\text{Index}(u)=\text{Index}_f(u)-1$ if $(u,z_u)_2<0$.
\end{proof}


\section{The proof of Theorem \ref{thm1}}

\begin{proof}
	Since $\bar{u}$ is a fully non-degenerate critical point of $I\left|_{S_{\rho/\sqrt{n}}}\right.$ with Lagrange multiplier $\bar{\lambda}$, it is not only non-degenerate but also freely non-degenerate. According to Definition \eqref{def1}, $B=\mathrm{D}^2I(\bar{u})+\lambda\mathcal{L}$ is an isomorphism of $H^1(\r^N)$. 
	Moreover, there exists $z_{\bar{u}}\in H^1(\r^N)$ such that $Bz_{\bar{u}}=\mathcal{L}\bar{u}$ and $(z_{\bar{u}},\bar{u})_2\neq 0.$ 
	Let $\{a_k\}_{k=1}^{\infty}\subset (\mathbb{Z}^N)^n $ be a sequence such that $d(a_k)\to \infty $ as $k\to\infty$, where $a_k=\left(a_k^1,a_k^2,\cdots, a_k^n\right)\in (\mathbb{Z}^N)^n $. 
	Without loss of generality, we assume that $a_k^1\equiv 0$ for all $k\in \mathbb{N}$. Otherwise, set $b_k^i:=a_k^i-a_k^1$; then $b_k^1\equiv 0$, and for any $i\neq j$ with $i,j=1,2,\cdots,n$, we have $|b_k^i-b_k^j|=|a_k^i-a_k^j|\to \infty$ as $ k\to\infty$. 
	For convenience, we set
	\begin{equation}\label{eq5}
		 v_k=\sum_{i=1}^{n}T_{a_k^i}\bar{u}.
	\end{equation}
	We now divide the proof of Theorem \ref{thm1} into the following seven steps.
	
	{\bf{Step 1.}} $\{v_k\}$ is bounded in $H^1(\r^N)$.
	
	According to $(V_2)$, we have
	\[\|v_k\|^2=\intrn \left|\nabla \left(\sum_{i=1}^{n}\bar{u}(x) \right)  \right|^2+ V(x+a_k^i)\left|\sum_{i=1}^{n}\bar{u}(x) \right| ^2\dif x
	=\left\| \sum_{i=1}^{n} \bar{u}(x)\right\|= n\left\|\bar{u} \right\| <\infty. \]
	
	{\bf{Step 2.}} We claim that
	\begin{equation}\label{eq28}
		\lim\limits_{k\to\infty}\left\|\nabla \Phi_\rho(v_k,\bar{\lambda})-\sum_{i=1}^n\nabla \Phi_{\rho/\sqrt{n}}(T_{a_k^i}\bar{u},\bar{\lambda}) \right\|_{\mathbb{L}(\mathbf{E})}= 0. 
	\end{equation}
	In fact, for any $(\phi,\mu)\in \mathbf{E}$ satisfying $\|(\phi,\mu) \|_\mathbf{E}=1 $, we have 
	\begin{equation}\label{eq25}
		\left\|\nabla \Phi_\rho(v_k,\bar{\lambda})-\sum_{i=1}^n\nabla \Phi_{\rho/\sqrt{n}}(T_{a_k^i}\bar{u},\bar{\lambda}) \right\|_{\mathbb{L}(\mathbf{E})}
		=\sup \left| \left\langle\nabla \Phi_\rho(v_k,\bar{\lambda})-\sum_{i=1}^n\nabla \Phi_{\rho/\sqrt{n}}(T_{a_k^i}\bar{u},\bar{\lambda}),(\phi,\mu) \right\rangle _\mathbf{E}\right|.
	\end{equation}
	A direct computation using \eqref{eq24} gives
	\begin{align}
		\left\langle \nabla \Phi_\rho(v_k,\bar{\lambda}),(\phi,\mu)\right\rangle _\mathbf{E}
		&=\left\langle \nabla I(v_k)\mathbin{+}\bar{\lambda} \mathcal{L}v_k,\phi\right\rangle \mathbin{+}\dfrac{\mu}{2}\left(|v_k|_2^2-\rho^2\right).\label{eq26}
	\end{align}
	Analogously, we can show that 
	\begin{align}
		\left\langle \sum_{i=1}^n\nabla \Phi_{\rho/\sqrt{n}}(T_{a_k^i}\bar{u},\bar{\lambda}),(\phi,\mu)\right\rangle_\mathbf{E}&=\sum_{i=1}^n\left\langle \nabla \Phi_{\rho/\sqrt{n}}(T_{a_k^i}\bar{u},\bar{\lambda}),(\phi,\mu)\right\rangle_\mathbf{E}\nonumber \\
		&=\sum_{i=1}^n\left\langle \left( \nabla I(T_{a_k^i}\bar{u})\mathbin{+}\bar{\lambda} \mathcal{L}T_{a_k^i}\bar{u},\dfrac{1}{2}\left(|T_{a_k^i}\bar{u}|_2^2-\dfrac{\rho^2}{n}\right)\right) ,(\phi,\mu) \right\rangle_\mathbf{E} \nonumber\\
		&=\sum_{i=1}^{n}\left[\left\langle \nabla I(T_{a_k^i}\bar{u})\mathbin{+}\bar{\lambda} \mathcal{L}T_{a_k^i}\bar{u}, \phi \right\rangle\mathbin{+}\dfrac{\mu}{2}\left(|T_{a_k^i}\bar{u}|_2^2-\dfrac{\rho^2}{n}\right)  \right] \nonumber\\
		&=\sum_{i=1}^{n}\left\langle \nabla I(T_{a_k^i}\bar{u})\mathbin{+}\bar{\lambda} \mathcal{L}T_{a_k^i}\bar{u}, \phi \right\rangle\mathbin{+}\dfrac{\mu}{2}\left(\sum_{i=1}^{n}|T_{a_k^i}\bar{u}|_2^2-\rho^2\right).\label{eq27}
	\end{align}
	Since $|a_k^i-a_k^j|\geq d(a_k)\to\infty$ for all $i\neq j$ and $\bar{u}$ is a critical point of $I\left|_{S_{\rho/\sqrt{n}}}\right.$, 
	\begin{align*}
		\left|  |v_k|^2_2-\sum_{i=1}^{n}|T_{a_k^i}\bar{u}|_2^2\right|&=\left| \left|\sum_{i=1}^{n}T_{a_k^i}\bar{u} \right|_2^2-\rho^2 \right| \\
        &=\left|n|\bar{u}|_2^2+\sum_{i\neq j}\left(T_{a_k^i}\bar{u},T_{a_k^j}\bar{u} \right)_2-\rho^2 \right| \\
		&=\left|\sum_{i\neq j}\left(T_{a_k^i-a_k^j}\bar{u},\bar{u} \right)_2 \right|\\
		&\leq \sum_{i\neq j}\left|\left(T_{a_k^i-a_k^j}\bar{u},\bar{u} \right)_2\right|\\
		&=o_k(1). 
	\end{align*}
	Moreover, combining $ v_k=\sum_{i=1}^{n}T_{a_k^i}\bar{u}\rightharpoonup \bar{u}$ with Lemma \ref{lem2}, we have
	\begin{align*}
		\left| \left\langle\nabla I(v_k)-\sum_{i=1}^{n}\nabla I(T_{a_k^i}\bar{u}),\phi  \right\rangle\right| &=\left|\left\langle\nabla J(v_k)-\sum_{i=1}^{n}\nabla J(T_{a_k^i}\bar{u}),\phi  \right\rangle \right| =o_k(1)\|\phi\|.
	\end{align*} 
	Substituting \eqref{eq26} and \eqref{eq27} into \eqref{eq25} yields
	\begin{align*}
		\left| \left\langle\nabla \Phi_\rho(v_k,\bar{\lambda})-\sum_{i=1}^n\nabla \Phi_{\rho/\sqrt{n}}(T_{a_k^i}\bar{u},\bar{\lambda}),(\phi,\mu) \right\rangle _\mathbf{E}\right| &\leq \left| \left\langle\nabla I(v_k)-\sum_{i=1}^{n}\nabla I(T_{a_k^i}\bar{u})\mathbin{+}\bar{\lambda}\mathcal{L}\left(v_k-\sum_{i=1}^{n}T_{a_k^i}\bar{u} \right),\phi  \right\rangle\right| \\
		&\quad +\dfrac{|\mu|}{2}\left|  |v_k|^2_2-\sum_{i=1}^{n}|T_{a_k^i}\bar{u}|_2^2\right| \\
		&=\left| \left\langle\nabla I(v_k)-\sum_{i=1}^{n}\nabla I(T_{a_k^i}\bar{u}),\phi  \right\rangle\right| +\dfrac{|\mu|}{2}\left|  |v_k|^2_2-\sum_{i=1}^{n}|T_{a_k^i}\bar{u}|_2^2\right|\\
		&\leq o_{k}(1)\|(\phi,\mu) \|_\mathbf{E}.
	\end{align*}
	Therefore, the proof of \eqref{eq28} is complete. 
	
	On the other hand, by $(V_2)$ and the fact that $\bar{u}$ is a critical point of $I\left|_{S_{\rho/\sqrt{n}}}\right.$ with multiplier $\bar{\lambda}$, we have
	\begin{equation}\label{eq30}
		\left\|\nabla \Phi_{\rho/\sqrt{n}}(T_{a_k^i}\bar{u},\bar{\lambda}) \right\|_{\mathbb{L}(\mathbf{E})}=\left\|\nabla \Phi_{\rho/\sqrt{n}}(\bar{u},\bar{\lambda}) \right\|_{\mathbb{L}(\mathbf{E})}=0
	\end{equation}
	for all $i=1,2,\cdots,n$ and all $k\in \mathbb{N}^+$. According to \eqref{eq30} and \eqref{eq28}, we obtain that 
	\begin{equation}\label{eq29}
	\left\|\nabla \Phi_\rho(v_k,\bar{\lambda}) \right\|_{\mathbb{L}(\mathbf{E})}\leq \left\|\nabla \Phi_\rho(v_k,\bar{\lambda})-\sum_{i=1}^n\nabla \Phi_{\rho/\sqrt{n}}(T_{a_k^i}\bar{u},\bar{\lambda}) \right\|_{\mathbb{L}(\mathbf{E})}+\sum_{i=1}^{n}\left\|\nabla \Phi_{\rho/\sqrt{n}}(T_{a_k^i}\bar{u},\bar{\lambda}) \right\|_{\mathbb{L}(\mathbf{E})}=o_{k}(1).
	\end{equation}
	
	{\bf{Step 3.}} For large $k$, the operator  $\text{D}^2\Phi_\rho(v_k,\bar{\lambda})\in \mathbb{L}(\mathbf{E})$ is invertible.
	
	For all $k\in \mathbb{N}$, we consider the operators 
	\begin{equation}\label{eq60}
		B_k:=\mathrm{D}^2I(v_k)+\bar{\lambda}\mathcal{L}.
	\end{equation}
	For any $\phi,\psi\in H^1(\r^N)$, we have 
	\begin{align}
		\left\langle B_k\phi, \psi \right\rangle
		&=\intrn \nabla \phi\cdot \nabla \psi +V(x)\phi\psi\dif x-\intrn \left( I_{\mu}\ast (f(v_k)\psi)\right)f(v_k)\phi\dif x-\intrn \left(I_{\mu}\ast F(v_k) \right)f^\prime (v_k)\phi\psi\dif x+\left\langle \bar{\lambda}\mathcal{L}\phi,\psi \right\rangle \nonumber\\
		&=\intrn \nabla \phi\cdot \nabla \psi +V(x)\phi\psi\dif x-\left\langle \text{D}^2J(v_k)\phi,\psi \right\rangle +\left\langle \bar{\lambda}\mathcal{L}\phi,\psi \right\rangle \nonumber\\
		&=\left\langle \left( \text{I}+\bar{\lambda}\mathcal{L}-\text{D}^2J(v_k)\right) \phi,\psi\right\rangle.\label{eq34}
	\end{align}
	Combining this with Lemma \ref{lem2}, we have 
	\begin{equation}\label{eq31}
	B_k=\text{I}+\bar{\lambda}\mathcal{L}-\text{D}^2J(v_k)=\text{I}+\bar{\lambda}\mathcal{L}-\sum_{i=1}^{n}\text{D}^2J(T_{a_k^i}\bar{u})+o_k(1).
	\end{equation}
	On the other hand, it follows from $(V_2)$ that
	\begin{equation}\label{eq32}
		T_{-a_k^j}\text{D}^2J(T_{a_k^j}\bar{u})T_{a_k^j}=\text{D}^2J(\bar{u})
	\end{equation}
	for all $j=1,2,\cdots,n$ and $k\in \mathbb{N}$.
	In fact, a direct computation shows that
	\begin{align*}
		\left\langle \text{D}^2J(\bar{u})\phi,\psi\right\rangle&=\intrn \intrn \dfrac{C_{N,\mu}F(\bar{u}(y))}{|x-y|^{N-\mu}} f^{\prime}(\bar{u}(x))\phi(x)\psi(x)\dif y\dif x
		-\intrn \intrn \dfrac{C_{N,\mu}f(\bar{u}(y))\psi(y)}{|x-y|^{N-\mu}} f(\bar{u}(x))\phi(x)\dif y\dif x\\
		&=\intrn \intrn \dfrac{C_{N,\mu}F(T_{a_k^i}\bar{u}(y))}{|x-y|^{N-\mu}} f^{\prime}(T_{a_k^i}\bar{u}(x))(T_{a_k^i}\phi(x))(T_{a_k^i}\psi(x))\dif y\dif x\\
		&\quad -\intrn \intrn \dfrac{C_{N,\mu}f(T_{a_k^i}\bar{u}(y))(T_{a_k^i}\psi(y))}{|x-y|^{N-\mu}} f(T_{a_k^i}\bar{u}(x))(T_{a_k^i}\phi(x))\dif y\dif x\\
		&=\left\langle \text{D}^2J(T_{a_k^i}\bar{u})T_{a_k^i}\phi,T_{a_k^i}\psi\right\rangle\\
		&=\left\langle T_{-a_k^i}\text{D}^2J(T_{a_k^i}\bar{u})T_{a_k^i}\phi,\psi\right\rangle .
	\end{align*}
	This implies that \eqref{eq32} holds. Note that for any $\phi\in H^1(\mathbb{R}^N)$ and $i\neq j$, we have  $T_{a_k^i-a_k^j}\phi\rightharpoonup 0$ in $H^1(\r^N)$. Thus
	\begin{align*}
		\left\langle \text{D}^2J(T_{a_k^j}\bar{u})T_{a_k^i}\phi,\psi\right\rangle
		&=\intrn \intrn \dfrac{C_{N,\mu}F(\bar{u}(y))}{|T_{-a_k^j}x-T_{-a_k^j}y|^{N-\mu}}f^{\prime}(\bar{u}(x))(T_{a_k^i-a_k^j}\phi(x))(T_{-a_k^j}\psi(x))\dif y\dif x\\
		&\quad -\intrn \intrn \dfrac{C_{N,\mu}f(\bar{u}(y))(T_{-a_k^j}\psi(y))}{|T_{-a_k^j}x-T_{-a_k^j}y|^{N-\mu}}f(\bar{u}(x))(T_{a_k^i-a_k^j}\phi(x))\dif y\dif x\\
		&=\intrn \intrn \dfrac{C_{N,\mu}F(\bar{u}(y))}{|x-y|^{N-\mu}}f^{\prime}(\bar{u}(x))(T_{a_k^i-a_k^j}\phi(x))(T_{-a_k^j}\psi(x))\dif y\dif x\\
		&\quad -\intrn \intrn \dfrac{C_{N,\mu}f(\bar{u}(y))(T_{-a_k^j}\psi(y))}{|x-y|^{N-\mu}}f(\bar{u}(x))(T_{a_k^i-a_k^j}\phi(x))\dif y\dif x\\
		&=\left\langle \text{D}^2J(\bar{u})T_{a_k^i-a_k^j}\phi,T_{-a_k^j}\psi\right\rangle \\
		&=\left\langle T_{a_k^j}\text{D}^2J(\bar{u})T_{a_k^i-a_k^j}\phi,\psi\right\rangle.
	\end{align*}
	Therefore
	\begin{equation}\label{eq33}
		\lim_{k\to\infty}\text{D}^2J(T_{a_k^j}\bar{u})T_{a_k^i}\phi=\lim_{k\to\infty}T_{a_k^j}\text{D}^2J(\bar{u})T_{a_k^i-a_k^j}\phi=0\quad \text{for all}\quad i\neq j.
	\end{equation}
	It follows from \eqref{eq33} and \eqref{eq31} that 
	\begin{align*}
		T_{-a_k^i}B_kT_{a_k^i}\phi
		&=\phi+\bar{\lambda}\mathcal{L}\phi-\sum_{j=1}^{n}T_{-a_k^i}\text{D}^2J(T_{a_k^j}\bar{u})T_{a_k^i}\phi+o_k(1)\\
		&=\phi+\bar{\lambda}\mathcal{L}\phi-\sum_{j=1}^{n}T_{a_k^j-a_k^i}\text{D}^2J(\bar{u})T_{a_k^i-a_k^j}\phi+o_k(1)\\
		&=\phi+\bar{\lambda}\mathcal{L}\phi-\text{D}^2J(\bar{u})\phi+o_k(1).
	\end{align*}
	By a calculation similar to the one leading to \eqref{eq34}, we can readily obtain 
	\[\left\langle B\phi, \psi \right\rangle= \left\langle \left( \text{I}+\bar{\lambda}\mathcal{L}-\text{D}^2J(\bar{u})\right) \phi,\psi\right\rangle. \]
	Thus, for all $\phi\in H^1(\r^N)$, we have 
	\begin{equation}\label{eq35}
		\lim_{k\to\infty}T_{-a_k^i}B_kT_{a_k^i}\phi=B\phi.
	\end{equation}
	It follows from \eqref{eq35} and $T_{a_k^i-a_k^j}B\phi\rightharpoonup 0$ in $H^1(\r^N)$ for all $i\neq j$ that
	\begin{equation}\label{eq37}
	T_{-a_k^i}B_kT_{a_k^j}\phi=	T_{a_k^j-a_k^i}(T_{-a_k^j}B_kT_{a_k^j}\phi)=T_{a_k^j-a_k^i}B\phi+o_k(1)\rightharpoonup 0\quad  \text{in}\quad H^1(\r^N).
	\end{equation}
	Now, we prove by contradiction that, for sufficiently large $k$, the operator $\text{D}^2\Phi_\rho(v_k,\bar{\lambda})\in \mathbb{L}(\mathbf{E})$ is invertible. Otherwise, there exist pairs $(w_k,\theta_k)\in \text{Ker}\text{D}^2\Phi_\rho(v_k,\bar{\lambda})$ with $\|(w_k,\theta_k)\|_{\mathbf{E}}=1$ such that 
	\begin{equation}\label{eq45}
		\lim_{k\to\infty}\text{D}^2\Phi_\rho(v_k,\bar{\lambda})(w_k,\theta_k)=0. 
	\end{equation}
	It follows from \eqref{eq36}, \eqref{eq60}, \eqref{eq46} and \eqref{eq3} that
	\[o_k(1)=\text{D}^2\Phi_\rho(v_k,\bar{\lambda})(w_k,\theta_k)=\left(B_kw_k+\theta_k\mathcal{L}v_k,\left(v_k,w_k \right)_2  \right). \] 
Thus, we have 
\begin{equation}\label{eq38}
	B_kw_k+\theta_k\mathcal{L}v_k\to 0\quad \text{in}\quad H^1(\r^N)\qquad \text{and} \qquad \left(v_k,w_k \right)_2\to 0 \quad \text{in}\quad \r.
\end{equation}
 Since $\|w_k\|^2+|\theta_k|^2=1$, we may assume that, up to a subsequence, $\left\lbrace T_{-a_k^i} w_k\right\rbrace$  converges weakly to $w^i$ in $H^1(\mathbb{R}^N)$ and $\left\lbrace \theta_k\right\rbrace $ converges to $\theta$ in $\mathbb{R}$. Combining \eqref{eq38} and \eqref{eq3}, we have 
	 \begin{equation}\label{eq39}
	 	\left\langle B_kw_k+\theta_k\mathcal{L}v_k, T_{a_k^i}z_{\bar{u}}\right\rangle=\left\langle B_kw_k,T_{a_k^i}z_{\bar{u}} \right\rangle+\theta_k\left(v_k,T_{a_k^i}z_{\bar{u}} \right) _{2}=o_k(1).
	 \end{equation}
Next, we claim that 
\begin{equation}\label{eq40}
	\left\langle B_kw_k,T_{a_k^i}z_{\bar{u}} \right\rangle=\left\langle w_k,B_kT_{a_k^i}z_{\bar{u}} \right\rangle.
\end{equation}	
Indeed, it follows from \eqref{eq60} and \eqref{eq3} that 	
\begin{align*}
	\left\langle B_kw_k,T_{a_k^i}z_{\bar{u}} \right\rangle&
	=\left\langle \mathrm{D}^2I(v_k)w_k,T_{a_k^i}z_{\bar{u}}\right\rangle +\bar{\lambda}\left\langle \mathcal{L} w_k,T_{a_k^i}z_{\bar{u}}\right\rangle \\
	&=\intrn \nabla \left(T_{a_k^i}z_{\bar{u}} \right) \cdot \nabla w_k+V(x)w_k\left(T_{a_k^i}z_{\bar{u}} \right)\dif x-
	\intrn \left( I_{\mu}\ast(f(v_k)(T_{a_k^i}z_{\bar{u}})\right)f(v_k) w_k\dif x\\
	&\quad -\intrn \left(I_{\mu}\ast F(v_k) \right)f^\prime (v_k)w_k(T_{a_k^i}z_{\bar{u}})\dif x+\bar{\lambda}\intrn w_kT_{a_k^i}z_{\bar{u}}\dif x\\
	&=\left\langle \mathrm{D}^2I(v_k)T_{a_k^i}z_{\bar{u}},w_k\right\rangle +\bar{\lambda}\left( T_{a_k^i}z_{\bar{u}}, w_k\right) _2\\
	&=\left\langle \mathrm{D}^2I(v_k)T_{a_k^i}z_{\bar{u}},w_k\right\rangle +\bar{\lambda}\left\langle  \mathcal{L}T_{a_k^i}z_{\bar{u}}, w_k\right\rangle \\
	&=\left\langle w_k,\left( \mathrm{D}^2I(v_k)+\bar{\lambda}\mathcal{L}\right) T_{a_k^i}z_{\bar{u}} \right\rangle \\
	&=\left\langle w_k,B_kT_{a_k^i}z_{\bar{u}} \right\rangle.
\end{align*}
	Substituting \eqref{eq40} into \eqref{eq39} and using $T_{-a_k^i} w_k\rightharpoonup  w^i$ in $H^1(\r^N)$ together with \eqref{eq35}, we obtain 
\begin{align*}
	o_k(1)&=\left\langle w_k,B_kT_{a_k^i}z_{\bar{u}} \right\rangle+\theta_k\left(v_k,T_{a_k^i}z_{\bar{u}} \right)_{2}=\left\langle T_{-a_k^i}w_k,T_{-a_k^i}B_kT_{a_k^i}z_{\bar{u}} \right\rangle+\theta_k\left(T_{-a_k^i}v_k, z_{\bar{u}} \right)_{2}\\
	&=\left\langle w^i,Bz_{\bar{u}}\right\rangle +\theta_k\left(\sum_{j=1}^{n}T_{a_k^j-a_k^i}\bar{u},z_{\bar{u}} \right)_2=\left\langle w^i,\mathcal{L}\bar{u} \right\rangle+ \theta \left(\bar{u},z_{\bar{u}} \right)_2\\
	&=\left(w^i,\bar{u} \right)_2+\theta \left(\bar{u},z_{\bar{u}} \right)_2.
\end{align*}
Thus $\left(w^i,\bar{u} \right)_2=-\theta \left(\bar{u},z_{\bar{u}} \right)_2$ for all $i=1,2,\cdots,n$. By \eqref{eq38} and \eqref{eq5}, 
\[o_k(1)=\left(v_k,w_k \right)_2=\sum_{i=1}^{n}\left(\bar{u}, T_{-a_k^i}w_k\right)_2=\sum_{i=1}^{n}\left(\bar{u},w^i \right)_2= -n\theta \left(\bar{u},z_{\bar{u}} \right)_2.  \]
Note that $\left(\bar{u},z_{\bar{u}} \right)_2\neq 0 $. 
We obtain that $\theta=0$. Combining Step 1 and \eqref{eq38}, we have $B_kw_k\to 0$ in $H^1(\r^N)$ as $n\to\infty$.
Let 
\begin{equation}\label{eq41}
	z_k:=w_k-\sum_{j=1}^{n}T_{a_k^j}w^j.
\end{equation}
It is not difficult to check that 
\begin{equation}\label{eq42}
	T_{-a_k^i}z_k=T_{-a_k^i}w_k-\sum_{j=1}^{n}T_{a_k^j-a_k^i}w^j\rightharpoonup 0\quad \text{in}\quad H^1(\r^N),
\end{equation}	
where $i=1,2,\cdots, n$. Fix any smooth test function $\phi\in C_0^\infty(\r^N)$. 
According to \eqref{eq41}, \eqref{eq37}, \eqref{eq35} and $B_kw_k\to 0$ in $H^1(\r^N)$, we obtain that
\begin{align*}
	o_k(1)&=\left\langle T_{-a_k^i}B_{k}w_{k}, \phi\right\rangle =\left\langle T_{-a_k^i}B_{k}z_k,\phi\right\rangle  +\left\langle\sum_{j=1}^{n} T_{-a_k^i}B_{k}T_{a_k^j}w^j,\phi\right\rangle \\
	&=\left\langle T_{-a_k^i}B_{k}z_k,\phi\right\rangle +\left\langle\sum_{j\neq i} T_{-a_k^i}B_{k}T_{a_k^j}w^j,\phi\right\rangle +\left\langle T_{-a_k^i}B_{k}T_{a_k^i}w^i,\phi\right\rangle \\
	&=\left\langle T_{-a_k^i}B_{k}z_k,\phi\right\rangle+o_k(1)+\left\langle Bw^i,\phi\right\rangle. 
\end{align*} 	
Thus
\begin{equation}\label{eq44}
	T_{-a_k^i}B_{k}z_k\rightharpoonup Bw^i\quad \text{in}\quad H^1(\r^N).
\end{equation}	
Arguing as in the proof of \eqref{eq33} and using \eqref{eq42}, we obtain
\begin{equation}\label{eq43}
	\left\langle T_{-a_k^i}\text{D}^2J(T_{a_k^j}\bar{u})z_k(x),\phi\right\rangle=\left\langle T_{a_k^j-a_k^i}\text{D}^2J(\bar{u})T_{-a_k^j}z_k(x),\phi\right\rangle=o_k(1).
\end{equation}	
It follows from \eqref{eq31}, \eqref{eq42} and \eqref{eq43} that 
\[	\left\langle T_{-a_k^i}B_kz_k,\phi\right\rangle=\left\langle(\text{I}+\bar{\lambda}\mathcal{L})T_{-a_k^i}z_k,\phi \right\rangle-\sum_{i=1}^{n}\left\langle T_{-a_k^i}\text{D}^2J(T_{a_k^i}\bar{u})z_k,\phi\right\rangle+o_k(1)=o_k(1) \]	
for $i=1,2,\cdots, n$. It follows from \eqref{eq44} that $Bw^i=0$ for any $i=1,2,\cdots, n$. As $B=\mathrm{D}^2I(\bar{u})+\lambda\mathcal{L}$ is an isomorphism of $H^1(\r^N)$, $w^i=0$. By the definition of $z_k$, we have $w_k=z_k$. Combining \eqref{eq31}, \eqref{eq42}, \eqref{eq43} (choosing $i=1$) and $a_k^1\equiv 0$, we obtain 
\begin{align*}
	o_k(1)&=B_kz_k=\left(\text{I}+\bar{\lambda}\mathcal{L} \right)z_k-\sum_{j=1}^{n}\text{D}^2J(T_{a_k^j}\bar{u})z_k+o_k(1)\\
	&=\left(\text{I}+\bar{\lambda}\mathcal{L} \right)z_k-no_k(1)+o_k(1)\\
	&=\left(\text{I}+\bar{\lambda}\mathcal{L} \right)z_k-\sum_{j=1}^{n}\text{D}^2J(\bar{u})T_{-a_k^j}z_k+o_k(1)\\
	&=\left(\text{I}+\bar{\lambda}\mathcal{L} \right)z_k-\text{D}^2J(\bar{u})T_{-a_k^1}z_k+o_k(1)\\
	&=\left(\text{I}+\bar{\lambda}\mathcal{L} \right)z_k-\text{D}^2J(\bar{u})z_k+o_k(1)\\
	&=Bz_k+o_k(1)\\
	&=Bw_k+o_k(1).
\end{align*}
Thus $Bw_k=o_k(1)$.	Since $B$ is an isomorphism of $H^1(\r^N)$, we obtain $w_k\to 0$ in $H^1(\r^N)$ as $k\to\infty$. Therefore 
\[1=\|(w_k,\theta_k)\|_{\mathbf{E}}^2=\|w_k\|^2+|\theta_k|^2\to 0\quad \text{as}\quad k\to\infty. \]
This leads to a contradiction.	
	
	{\bf{Step 4.}}  We claim that there exists $K>0$ such that
	\[M:=\sup_{k\geq K}\left\|\left(\text{D}^2\Phi_\rho(v_k,\bar{\lambda}) \right)^{-1}  \right\|_{\mathbb{L}(\mathbf{E})}<\infty.\]
	
	 It follows from Step 3 that there exists a constant $K>0$ such that, for all $k\geq K$, the operator $\text{D}^2\Phi_\rho(v_k,\bar{\lambda})$ is invertible. Next, we argue by contradiction. If the bound fails, there is a subsequence of $\{k\}$, still denoted by $\{k\}$, such that
	 \[\inf_{\|(w,\theta)\|_{\mathbf{E}}=1}\left\|\text{D}^2\Phi_\rho(v_k,\bar{\lambda})(w,\theta) \right\|_{\mathbf{E}}=\dfrac{1}{\left\|\left(\text{D}^2\Phi_\rho(v_k,\bar{\lambda}) \right)^{-1}  \right\|_{\mathbb{L}(\mathbf{E})}}\to 0\quad \text{as}\quad k\to\infty. \]
	 Thus there exist pairs $(w_k,\theta_k)\in \mathbf{E}$ with $\|(w_k,\theta_k)\|_{\mathbf{E}}=1$ such that \eqref{eq45} holds. An argument analogous to that in Step 3 yields the same contradiction.
	
	{\bf{Step 5.}} We prove the existence of normalized multibump solutions.
	
	We will use the fixed-point theorem to complete the proof of Theorem \ref{thm1}. By the definition of $\Phi_{\rho}$ (see \eqref{eq46}), $(u,\lambda)\in \mathbf{E}$ is a weak solution of \eqref{eq1} if and only if $(u,\lambda)\in \mathbf{E}$ is a critical point of $\Phi_{\rho}$. We define the mapping $\Psi_k : \mathbf{E}\to \mathbf{E}$ as follows: 
	\begin{equation}\label{eq49}
		\Psi_k(u,\lambda)=(u,\lambda)-\left(\text{D}^2\Phi_\rho(v_k,\bar{\lambda}) \right)^{-1} \nabla \Phi_\rho (u,\lambda).
	\end{equation}
	Thus $(u,\lambda)\in \mathbf{E}$ is a critical point of $\Phi_{\rho}$ if and only if $\Psi_k(u,\lambda)=(u,\lambda)$.
	Clearly, $\nabla \Psi_k(v_k,\bar{\lambda})=0.$
	It follows from \eqref{eq29} that 
	\begin{equation}\label{eq47}
		\left\|\nabla \Phi_\rho(v_k,\bar{\lambda}) \right\|_{\mathbb{L}(\mathbf{E})}\to 0\quad \text{as} \quad k\to\infty.
	\end{equation}
	By Step 1 and the uniform continuity of $\text{D}^2\Phi_\rho$ on bounded subsets of $\mathbf{E}$, there exists $\delta_1>0$ such that 
	\begin{equation}\label{eq48}
		\left\|\text{D}^2\Phi_\rho(u,\lambda)-\text{D}^2\Phi_\rho(v_k,\bar{\lambda}) \right\|_{\mathbb{L}(\mathbf{E})}<\dfrac{1}{2M} 
	\end{equation}
	for all $ (u,\lambda)\in B_{\delta_1}((v_k,\bar{\lambda}))$, where $B_{\delta_1}((v_k,\bar{\lambda})):=\left\lbrace (u,\lambda): \left\|(u,\lambda)-(v_k,\bar{\lambda}) \right\|_{\mathbf{E}}<\delta_1 \right\rbrace \subset \mathbf{E}$. On the other hand, by \eqref{eq47}, for large $k$, we have 
	\begin{equation}\label{eq50}
		\left\|\nabla \Phi_\rho(v_k,\bar{\lambda}) \right\|_{\mathbb{L}(\mathbf{E})}<\dfrac{\delta_1}{2M}.
	\end{equation}	
It follows from \eqref{eq48} and \eqref{eq49} that 	
\begin{align*}
	\left\| \nabla \Psi_k(u,\lambda)\right\|_{\mathbb{L}(\mathbf{E})} &=\left\|\text{I}-\left(\text{D}^2\Phi_\rho(v_k,\bar{\lambda}) \right)^{-1} \text{D}^2\Phi_\rho(u,\lambda) \right\| _{\mathbb{L}(\mathbf{E})}\\
	&=\left\|\left(\text{D}^2\Phi_\rho(v_k,\bar{\lambda}) \right)^{-1}\left(\text{D}^2\Phi_\rho(v_k,\bar{\lambda})-\text{D}^2\Phi_\rho (u,\lambda) \right)  \right\|_{\mathbb{L}(\mathbf{E})} \\
	&<\dfrac{1}{2}, 
\end{align*}
where $ (u,\lambda)\in B_{\delta_1}((v_k,\bar{\lambda}))$. Thus
\begin{equation}\label{eq51}
	\left\|\Psi_k(u_1,\lambda_1)-\Psi_k(u_2,\lambda_2) \right\|_{\mathbf{E}}< \dfrac{1}{2} \left\|(u_1,\lambda_1)-(u_2,\lambda_2) \right\|_{\mathbf{E}} 
\end{equation}	
for all $(u_1,\lambda_1),(u_2,\lambda_2)\in B_{\delta_1}((v_k,\bar{\lambda}))$. It follows	that $\Psi_k$ defines a contraction mapping on the ball $B_{\delta_1}((v_k,\bar{\lambda}))$.
Next, we check that $\Psi_k\left(B_{\delta_1}((v_k,\bar{\lambda})) \right) \subset B_{\delta_1}((v_k,\bar{\lambda})).$ 
Let $(u,\lambda)\in B_{\delta_1}((v_k,\bar{\lambda}))$. 
It follows from \eqref{eq49}, \eqref{eq50} and \eqref{eq51} that 
\begin{align*}
	\left\|\Psi_k(u,\lambda)-(v_k,\bar{\lambda}) \right\|_{\mathbf{E}}&\leq \left\|\Psi_k(u,\lambda)-\Psi_k(v_k,\bar{\lambda}) \right\|_{\mathbf{E}}+\left\|\Psi_k(v_k,\bar{\lambda})-(v_k,\bar{\lambda}) \right\|_{\mathbf{E}}\\
	&<\dfrac{1}{2} \left\|(u,\lambda)-(v_k,\bar{\lambda}) \right\|_{\mathbf{E}}+\left\|\left(\text{D}^2\Phi_\rho(v_k,\bar{\lambda}) \right)^{-1} \nabla \Phi_\rho (v_k,\bar{\lambda}) \right\|_{\mathbf{E}} \\
	&<\dfrac{\delta_1}{2}+M\dfrac{\delta_1}{2M}\\
	&=\delta_1.    
\end{align*}
By the arbitrariness of $(u,\lambda)$, we get $\Psi_k\left(B_{\delta_1}((v_k,\bar{\lambda})) \right) \subset B_{\delta_1}((v_k,\bar{\lambda})).$ 
Applying Banach's fixed point theorem, for all sufficiently large $k$, we obtain a unique $ (u_k,\lambda_k)\in B_{\delta_1}((v_k,\bar{\lambda}))$ with $\Psi_k(u_k,\lambda_k)=(u_k,\lambda_k)$. This implies that $(u_k,\lambda_k)\in \mathbf{E}$ is a weak solution of \eqref{eq1}.
Let $\va>0$ be an arbitrary but fixed small number, and set $\delta:=\min \{\va,\delta_1\}$. Since $B_\delta((v_k,\bar{\lambda}))\subset B_{\delta_1}((v_k,\bar{\lambda}))$, \eqref{eq48} remains valid throughout $B_\delta((v_k,\bar{\lambda}))$. Arguing as above, we obtain $\|(u_k,\lambda_k)-(v_k,\bar{\lambda})\|_{\mathbf{E}}<\delta\leq \va$. Consequently, \eqref{eq18} is established.

For simplicity, in what follows we shall always assume that  $\bar{u}>0$, $f(\bar{u})\geq 0$, and $f(\bar{u})\not\equiv 0$.
	
{\bf{Step 6.}} We check that $-\bar{\lambda}<\ga:=\inf \sigma(-\Delta +V).$

Since the function $\bar{u}>0$ is a fully non-degenerate critical point of $I\left|_{S_{\rho/\sqrt{n}}}\right.$ with Lagrange multiplier $\bar{\lambda}$ and $f(\bar{u})>0$, we have
\begin{align*}
\left\{\begin{array}{ll}
\left(-\Delta +V-W \right)\bar{u}=-\bar{\lambda} \bar{u},\\
\int_{\mathbb{R}^{N}}|\bar{u}(x)|^{2}\dif x=\dfrac{\rho^2}{n},
\end{array} \right.
\end{align*}
where 
\[W(x):=\dfrac{\left( I_{\mu}\ast F(\bar{u})\right)f(\bar{u})}{\bar{u}}\geq 0. \]
It follows from Proposition \ref{pro1} that 
\begin{equation}\label{eq52}
	-\bar{\lambda}\not\in \sigma(-\Delta +V-J^{\prime \prime}(\bar{u})).
\end{equation}
Moreover, by standard elliptic estimates, $\bar{u}(x)\to 0$ as $|x|\to\infty$, and the same holds for the functions $W$, $x\mapsto (I_\mu\ast f(\bar{u}))f(\bar{u})$ and $x\mapsto (I_\mu \ast F(\bar{u}))f^\prime (\bar{u})$. Let $L_1:=-\Delta +V$ and $L_2:=-\Delta +V-W$. It follows from \eqref{eq52}  and \cite[Corollary 10]{HS1996} that 
\begin{align*}
	-\bar{\lambda}\not\in\sigma_{\text{ess}}(-\Delta +V-J^{\prime \prime}(\bar{u}))=\sigma_{\text{ess}}(L_1)=\sigma_{\text{ess}}(L_2),
\end{align*}
where $\sigma_{\text{ess}}$ denotes the essential spectrum.
Hence, $-\bar{\lambda}$ is an isolated eigenvalue of the operator $L_2$. Combining this with $\bar{u}>0$, we have $-\bar{\lambda}=\inf \sigma(L_2)$ and $-\bar{\lambda}$ is a simple eigenvalue. It follows from $W\geq 0$ that, for any $v\in H^1(\mathbb{R}^N)$, 
\begin{align*}
	\left\langle L_2v,v \right\rangle=\intrn \left( |\nabla v|^2+Vv^2-Wv^2\right)\dif x \leq\intrn \left( |\nabla v|^2+Vv^2\right)\dif x =\left\langle L_1v,v \right\rangle.  
\end{align*}
Thus 
\[-\bar{\lambda}=\inf \sigma(L_2)\leq \inf \sigma(L_1) .\]
We now rule out the equality case. If $-\bar{\lambda}= \inf \sigma(L_1)$, then $-\bar{\lambda}$ is an isolated and simple eigenvalue of the operator $L_1$. It follows from $\bar{u}>0$, $f(\bar{u})\geq 0$, and $f(\bar{u})\not\equiv 0$ that 
\[\intrn W(x)v^2\dif x>0 \]
for all $v\in H^1(\mathbb{R}^N)\setminus\{0\}$.
Thus 
\[-\bar{\lambda}=\dfrac{\left\langle L_1v,v \right\rangle}{\|v\|^2}>\dfrac{\left\langle L_2v,v \right\rangle}{\|v\|^2}=-\bar{\lambda}.  \]
This is a contradiction.
	
{\bf{Step 7.}}  $u_k>0$ for $k$ large enough.  	

Since $\bar{u}>0$ and $v_k=\sum_{i=1}^{n}T_{a_k^i}\bar{u}$, \eqref{eq18} gives $\|u_k^-\|=o_k(1)$, where $u_k^-:=\min \{u_k,0\}$.	Let $\va\in (0,\gamma+\bar{\lambda})$.
Since $(u_k,\lambda_k)\in \mathbf{E}$ solves Eq.~\eqref{eq1}, we may use $-\bar{\lambda}<\ga$, \eqref{eq18} and \eqref{eq20} to obtain
\begin{align*}
	(\gamma+\bar{\lambda})\|u_k^-\|^2&\leq \intrn |\nabla u_k^-|^2+(V(x)+\bar{\lambda})|u_k^-|^2\dif x\\
	&= \intrn |\nabla u_k^-|^2+(V(x)+\lambda_k)|u_k^-|^2\dif x+\intrn (\bar{\lambda}-\lambda_k)|u_k^-|^2\dif x\\
	&=\intrn (I_\mu \ast F(u_k^-))f(u_k^-)u_k^-\dif x+o_{k}(1)|u_k^-|_2^2\\
	&\leq \va (\|u_k^-\|_{L^2(\r^N)}^2+\|u_k^-\|_{L^{2^\ast}(\r^N)}^{2^\ast})+C_\va \|u_k^-\|_{L^p(\r^N)}^p+o_{k}(1)\|u_k^-\|_{L^2(\r^N)}^2\\
	&=o_k(1).
\end{align*}
Hence $u_k^-=0$ for large $k$. This implies $u_k(x)\geq 0$ on $\r^N$ for large $k$. By the strong maximum principle, $u_k>0$ for $k$ large enough.  
	
\end{proof}

\section{The proof of Theorem \ref{thm2}}

\begin{proof}
	Consider the self-adjoint operator
	\[C_k:=\text{D}^2I(u_k)+\lambda _k\mathcal{L}\in \mathbb{L}(H^1(\r^N))\quad \text{for all}\quad k\in \mathbb{N}. \]
We now divide the proof of Theorem \ref{thm2} into the following five steps.

{\bf{Step 1.}}  $\text{Index}_f(u_k)\geq n \text{Index}_f(\bar{u})$.

Let $M\subset H^1(\r^N)$ denote the subspace spanned by all negative eigenvalues of the operator $B=\mathrm{D}^2I(\bar{u})+\lambda\mathcal{L}$. Thus $B$ is an isomorphism of $H^1(\r^N)$ and $\text{dim}M=\text{Index}_f(\bar{u})$. Moreover, it follows from Definition \ref{def2} that there exists $\delta>0$ such that 
\begin{equation}\label{eq53}
	\left\langle B\eta ,\eta \right\rangle \leq -\delta \|\eta \|^2\quad \text{for all} \quad \eta \in M,\qquad \left\langle B\zeta,\zeta\right\rangle \geq \delta \|\zeta\|^2\quad \text{for all} \quad \zeta \in M^\bot.
\end{equation}
Let 
\begin{equation}\label{eq55}
	M_k:=\bigoplus_{i=1}^{n}T_{a_k^i}M\subset H^1(\r^N),
\end{equation}
where $T_{a_k^i}M=\{\eta(x-a_k^i): \eta\in M\}$ and $k\in \mathbb{N}$. 
Since $|a_k^i-a_k^j|\geq d(a_k)\to\infty$ as $k\to\infty$ for all $i\neq j$, we know that
\begin{equation}\label{eq54}
	\text{dim}M_k=n\text{dim}M=n\text{Index}_f(\bar{u})< \infty
\end{equation}
for large $k$. Let $w_k\in M_k$ with $\|w_k\|=1$. Then it follows from \eqref{eq55} that there exist $\eta_k^i\in M$ such that 
\begin{equation}\label{eq57}
	w_k=\sum_{i=1}^{n}T_{a_k^i}\eta_k^i.
\end{equation}
By \eqref{eq54}, we may assume that 
\begin{equation}\label{eq56}
	\lim\limits_{k\to\infty}\eta_{k}^i=\eta^i\in M
\end{equation}
for all $i=1,2,\cdots,n$. According to $(V_2)$, \eqref{eq56}, and \eqref{eq57}, we have 
\begin{align}\label{eq58}
	1
	&
	=\left\|\sum_{i=1}^{n}T_{a_k^i}\eta_k^i \right\|^2\nonumber\\
	&=\intrn \left|\sum_{i=1}^n\nabla \eta_{k}^i(y) \right|^2+V(y+a_k^i)\left|\sum_{i=1}^n\eta_{k}^i(y) \right|^2\dif y\nonumber\\ 
	&=\intrn \left|\sum_{i=1}^n\nabla \eta_{k}^i(y) \right|^2+V(y)\left|\sum_{i=1}^n\eta_{k}^i(y) \right|^2\dif y\nonumber\\
	&=\sum_{i=1}^{n}\|\eta_{k}^{i}\|^2+ \sum_{i\neq j}\intrn \nabla \eta_k^i\cdot \nabla \eta_k^j+V(y)\eta_k^i\cdot \eta_k^j\dif y\nonumber\\
	&=\sum_{i=1}^{n}\|\eta^i\|^2+o_k(1).
\end{align}
Combining \eqref{eq37}, \eqref{eq35}, \eqref{eq53} and \eqref{eq58}, we obtain 
\begin{align*}
	\left\langle B_kw_k,w_k\right\rangle &=\left\langle B_k\left(\sum_{j=1}^{n}T_{a_k^j}\eta_k^j \right),\sum_{i=1}^{n}T_{a_k^i}\eta_k^i  \right\rangle\\ &=\sum_{i=1}^{n}\sum_{j=1}^{n}\left\langle B_kT_{a_k^j}\eta_k^j, T_{a_k^i}\eta_k^i\right\rangle \\
	&=\sum_{i=1}^{n}\sum_{j=1}^{n}\left\langle T_{-a_k^i}B_kT_{a_k^j}\eta_k^j, \eta_k^i\right\rangle\\
	&=\sum_{i=1}^{n}\left\langle B\eta^i,\eta^i \right\rangle +o_k(1)\\
	&\leq -\delta\left(  \sum_{i=1}^{n}\|\eta^i\|^2\right) +o_k(1)\\
	&=-\delta\left(1-o_k(1) \right)+o_k(1)\\
	&=-\delta+o_k(1).
\end{align*}
This means that
\begin{equation}\label{eq59}
	\limsup_{k\to\infty}\left\langle B_kw_k,w_k\right\rangle\leq -\delta.
\end{equation}
Using the definitions of $C_k$ and $B_k$ together with \eqref{eq59} and \eqref{eq18}, we have 
\[\limsup_{k\to\infty}\left\langle C_kw_k,w_k \right\rangle\leq \limsup_{k\to\infty}\left\langle (C_k-B_k)w_k,w_k \right\rangle + \limsup_{k\to\infty}\left\langle B_kw_k,w_k \right\rangle\leq -\delta.\]
Combining $w_k\in M_k$, $\|w_k\|=1$, \eqref{eq54} and Definition \ref{def2}, we have  $\text{Index}_f(u_k)\geq n \text{Index}_f(\bar{u})$.

{\bf{Step 2.}}  $\text{Index}_f(u_k)\leq n \text{Index}_f(\bar{u})$.

Let $\omega_k\in M_k^\perp$ with $\|\omega_k\|=1$. Without loss of generality, we may assume $T_{-a_k^i}\omega_k\rightharpoonup \omega^i$ in $H^1(\r^N)$ for all $i=1,2,\cdots, n.$
Let $\eta\in M$. Combining $T_{a_k^i}\eta\in M_k$, $\omega_k\in M_k^\perp$ and \eqref{eq4}, we have 
\begin{equation*}
	0=\left\langle \omega_k,T_{a_k^i}\eta\right\rangle =\left\langle T_{-a_k^i}\omega_k,\eta\right\rangle=\left\langle\omega^i,\eta \right\rangle +o_k(1).
\end{equation*}
Thus $\omega^i\in M^\perp$. It follows from \eqref{eq53} that 
\begin{equation}\label{eq64}
	\left\langle B\omega^i, \omega^i\right\rangle \geq \delta \|\omega^i\|^2.
\end{equation}
Let 
\begin{equation}\label{eq65}
	\nu_k:=\omega_k-\sum_{i=1}^nT_{a_k^i}\omega^i.
\end{equation}
Then, for all $\phi\in H^1(\r^N)$ and $j=1,2,\cdots,n$, we have  
\begin{equation}\label{eq61}
	\left\langle T_{-a_k^j}\nu_k,\phi\right\rangle=o_{k}(1).
\end{equation}
Indeed, a direct computation shows that
\begin{align*}
	\left\langle T_{-a_k^j}\nu_k,\phi\right\rangle&=\left\langle T_{-a_k^j}\omega_k, \phi\right\rangle-\sum_{i=1}^n\left\langle T_{a_k^i-a_k^j}\omega^i,\phi\right\rangle\\
	&=\left\langle \omega^i,\phi\right\rangle +o_k(1) -\left\langle\omega^i,\phi \right\rangle \\
	&=o_k(1).
\end{align*}
In particular,
\begin{equation*}
	\left\langle \nu_k,\phi\right\rangle =\left\langle T_{-a_k^1}\nu_k,\phi\right\rangle=o_k(1).
\end{equation*}
Moreover, by \eqref{eq65} and \eqref{eq61}, we have 
\begin{align}\label{eq68}
	\|\omega_k\|^2&=\left\langle \nu_k+\sum_{i=1}^nT_{a_k^i}\omega^i, \nu_k+\sum_{i=1}^nT_{a_k^i}\omega^i\right\rangle\nonumber\\
	&=\left\langle \nu_k,\nu_k \right\rangle+2\sum_{i=1}^n\left\langle T_{a_k^i}\omega^i,\nu_k \right\rangle +\sum_{j=1}^n\sum_{i=1}^n \left\langle T_{a_k^i}\omega^i,T_{a_k^j}\omega^j \right\rangle\nonumber\\
	&=\|\nu_k\|^2+2\sum_{i=1}^n\left\langle\omega^i, T_{-a_k^i}\nu_k \right\rangle +\sum_{j=1}^n\sum_{i=1}^n \left\langle \omega^i,T_{a_k^j-a_k^i}\omega^j \right\rangle\nonumber\\
	&=\|\nu_k\|^2+o_k(1)+\sum_{i=1}^n\|\omega^i\|^2.
\end{align}
Let $P_M\in \mathbb{L}(H^1(\mathbb{R}^N), M)$ denote the orthogonal projection operator. Then
\begin{equation}\label{eq67}
	P_M\nu_k=P_M\left(\omega_k-\sum_{i=1}^nT_{a_k^i}\omega^i \right)=P_M\omega_k-\sum_{i=1}^nT_{a_k^i}P_M\omega^i=0. 
\end{equation}
Moreover, 
\[(\text{I}-P_M)\nu_k=\nu_k-P_M\nu_k=\nu_k\in M^\perp.\]
It follows from \eqref{eq67}, \eqref{eq68} and \eqref{eq53} that 
\begin{align}\label{eq69}
	\left\langle B\nu_k, \nu_k \right\rangle&=\left\langle B\left(P_M\nu_k+(\text{I}-P_M)\nu_k \right), \left(P_M\nu_k+(\text{I}-P_M)\nu_k \right) \right\rangle \nonumber\\
	&=\left\langle B(\text{I}-P_M)\nu_k, (\text{I}-P_M)\nu_k\right\rangle\nonumber\\
	&\geq \delta \|\nu_k\|^2\nonumber\\
	&\geq \delta\|\omega_k\|^2-\delta\left( \sum_{i=1}^n\|\omega^i\|^2\right) +o_k(1).
\end{align} 
By $(V_2)$, Lemma \ref{lem2}, \eqref{eq60}, \eqref{eq3}, \eqref{eq32}, \eqref{eq4}, 
and \eqref{eq69}, we see that
\begin{align}\label{eq63}
	\left\langle B_k\nu_k,\nu_k \right\rangle
	&=\left\langle \mathrm{D}^2I(v_k)\nu_k,\nu_k\right\rangle+\bar{\lambda}\left\langle \mathcal{L} \nu_k,\nu_k \right\rangle\nonumber\\
	&=\|\nu_k\|^2-\left\langle \mathrm{D}^2J\left(\sum_{i=1}^nT_{a_k^i}\bar{u} \right)\nu_k,\nu_k  \right\rangle + \bar{\lambda}\|\nu_k\|_{L^{2}(\r^N)}^2\nonumber\\
	&=\|\nu_k\|^2-\sum_{i=1}^n\left\langle\mathrm{D}^2J(T_{a_k^i}\bar{u})\nu_k,\nu_k   \right\rangle +\bar{\lambda}\|\nu_k\|_{L^{2}(\r^N)}^2+o_k(1)\nonumber\\
	&=\|\nu_k\|^2-\sum_{i=1}^n\left\langle T_{-a_k^i}\mathrm{D}^2J(T_{a_k^i}\bar{u})\nu_k,T_{-a_k^i}\nu_k   \right\rangle +\bar{\lambda}\|\nu_k\|_{L^{2}(\r^N)}^2+o_k(1)\nonumber\\
	&=\|\nu_k\|^2-\sum_{i=1}^n\left\langle T_{-a_k^i}\mathrm{D}^2J(T_{a_k^i}\bar{u})T_{a_k^i}T_{-a_k^i}\nu_k,T_{-a_k^i}\nu_k   \right\rangle +\bar{\lambda}\|\nu_k\|_{L^{2}(\r^N)}^2+o_k(1)\nonumber\\
	&=\|\nu_k\|^2-\sum_{i=1}^n\left\langle\mathrm{D}^2J(\bar{u})T_{-a_k^i}\nu_k,T_{-a_k^i}\nu_k \right\rangle+\bar{\lambda}\|\nu_k\|_{L^{2}(\r^N)}^2+o_k(1)\nonumber\\
	&=\|\nu_k\|^2+\bar{\lambda}\|\nu_k\|_{L^{2}(\r^N)}^2+o_k(1)\nonumber\\
	&=\|\nu_k\|^2-\left\langle\mathrm{D}^2J(\bar{u})\nu_k, \nu_k\right\rangle +\bar{\lambda}|\nu_k|_2^2+o_k(1)\nonumber\\
	&=\left\langle B\nu_k, \nu_k \right\rangle +o_k(1)\nonumber\\
	&\geq \delta\|\omega_k\|^2-\delta\left( \sum_{i=1}^n\|\omega^i\|^2\right) +o_k(1).
\end{align}
Combining \eqref{eq65}, \eqref{eq35}, \eqref{eq61}, \eqref{eq64} and \eqref{eq63}, we obtain 
\begin{align*}
	\left\langle B_k\omega_k, \omega_k\right\rangle&=\left\langle B_k\left(\nu_k+\sum_{i=1}^nT_{a_k^i}\omega^i \right),\left(\nu_k+\sum_{i=1}^nT_{a_k^i}\omega^i \right) \right\rangle \\
	&=\left\langle B_k\nu_k,\nu_k \right\rangle+2\sum_{i=1}^n\left\langle B_kT_{a_k^i}\omega^i,\nu_k \right\rangle +\sum_{j=1}^n\sum_{i=1}^n \left\langle B_kT_{a_k^i}\omega^i,T_{a_k^j}\omega^j \right\rangle \\
	&=\left\langle B_k\nu_k,\nu_k \right\rangle
	+2\sum_{i=1}^n\left\langle T_{-a_k^i}B_kT_{a_k^i}\omega^i,T_{-a_k^i}\nu_k \right\rangle +\sum_{j=1}^n\sum_{i=1}^n \left\langle T_{-a_k^j}B_kT_{a_k^i}\omega^i,\omega^j \right\rangle \\
	&=\left\langle B_k\nu_k,\nu_k \right\rangle
	+2\sum_{i=1}^n\left\langle B\omega^i,T_{-a_k^i}\nu_k \right\rangle
	+\sum_{j=1}^n\sum_{i=1}^n \left\langle B_kT_{a_k^i-a_k^j}\omega^i,\omega^j \right\rangle+o_k(1)\\
	&=\left\langle B_k\nu_k,\nu_k \right\rangle+\sum_{i=1}^n \left\langle B\omega^i,\omega^i \right\rangle+o_k(1)\\
	&\geq \left\langle B\nu_k, \nu_k \right\rangle+\delta \left( \sum_{i=1}^n \|\omega^i\|^2\right)+o_k(1)\\
	&\geq \delta\|\omega_k\|^2+o_k(1).
\end{align*} 
This means that
\begin{equation}\label{eq71}
	\liminf\limits_{k\to\infty}\left\langle B_k\omega_k, \omega_k\right\rangle\geq \delta>0.
\end{equation}
Using the definitions of $C_k$ and $B_k$ together with \eqref{eq71} and \eqref{eq18}, we have 
\[\liminf_{k\to\infty}\left\langle C_k\omega_k,\omega_k \right\rangle\geq \liminf_{k\to\infty}\left\langle (C_k-B_k)\omega_k,\omega_k \right\rangle + \liminf_{k\to\infty}\left\langle B_k\omega_k,\omega_k \right\rangle\geq \delta>0.\]
Combining $\omega_k\in M_k^\perp$, $\|w_k\|=1$, \eqref{eq54} and Definition \ref{def2}, we have  $\text{Index}_f(u_k)\leq n \text{Index}_f(\bar{u})$. Thus
\begin{equation}\label{eq70}
	\text{Index}_f(u_k)= n \text{Index}_f(\bar{u}).
\end{equation}

{\bf{Step 3.}}  Each $u_k$ is a fully non-degenerate critical point of $I\left|_{S_\rho}\right.$ with Lagrange multiplier $\lambda_k$ when $k$ is large enough.

It follows from \eqref{eq59} and \eqref{eq71} that there exists $\kappa>0$ such that $\sigma(C_k)\cap (-\kappa,\kappa)=\emptyset$ for large $k$. So $0\not\in \sigma(C_k)$. Thus $C_k\in \mathbb{L}(H^1(\r^N))$ is invertible. This means that each $u_k$ is a freely non-degenerate critical point of $I\left|_{S_\rho}\right.$ with Lagrange multiplier $\lambda_k$ when $k$ is large enough. Furthermore,
\[\|C_k^{-1}\|_{\mathbb{L}(H^1(\r^N))}=\dfrac{1}{\text{dist}(0,\sigma(C_k))}\leq \dfrac{1}{\kappa}<\infty. \]
Since $\bar{u}$ is a fully non-degenerate critical point, we have $(\bar{u},z_{\bar{u}})_2\neq 0$, where $z_{\bar{u}}=B^{-1}\mathcal{L}\bar{u}$.
Let $z_{u_k}:=C_k^{-1}\mathcal{L}u_k$. By the definition of a fully non-degenerate critical point, it is sufficient to prove the following equation:
\begin{equation}\label{eq72}
	\text{sgn}(u_k,z_{u_k})_2=\text{sgn}(\bar{u},z_{\bar{u}})_2.
\end{equation}
For any $\var\in H^1(\r^N)$, using the definitions of $C_k$ and $B_k$ together with \eqref{eq35} and \eqref{eq18}, we obtain 
\begin{equation*}
	T_{-a_k^i}C_kT_{a_k^i}\psi=T_{-a_k^i}B_kT_{a_k^i}\psi+o_k(1)=B\psi+o_k(1),
\end{equation*}
where $\psi=B^{-1}\var$. Since $\|u_k\|\leq \|u_k-v_k\|+\|v_k\|< +\infty$ and $T_{-a_k^i}u_k\rightharpoonup \bar{u}$ in $H^1(\r^N)$, we have 
\begin{align}\label{eq73}
	\left\langle z_{\bar{u}}, \var\right\rangle &=\left\langle B^{-1}\mathcal{L}\bar{u}, \var\right\rangle =\left\langle \mathcal{L}\bar{u}, B^{-1}\var\right\rangle=\left\langle \mathcal{L}T_{-a_k^i}u_k,B^{-1}\var \right\rangle +o_k(1)\nonumber\\
	&=\left\langle T_{-a_k^i}\mathcal{L}u_k,B^{-1}\var \right\rangle +o_k(1)=\left\langle \mathcal{L}u_k,T_{a_k^i}B^{-1}\var \right\rangle +o_k(1)\nonumber\\
	&=\left\langle C_kz_{u_k},T_{a_k^i}B^{-1}\var\right\rangle +o_k(1)=\left\langle z_{u_k},C_kT_{a_k^i}B^{-1}\var\right\rangle +o_k(1)\nonumber\\
	&=\left\langle T_{-a_k^i}z_{u_k}, T_{-a_k^i}C_kT_{a_k^i}B^{-1}\var\right\rangle +o_k(1)\nonumber\\
	&=\left\langle T_{-a_k^i}z_{u_k}, B\psi\right\rangle +o_k(1)\nonumber\\
	&=\left\langle T_{-a_k^i}z_{u_k}, \var\right\rangle +o_k(1).
\end{align}
Combining \eqref{eq73} and \eqref{eq18}, we obtain
\begin{align*}
	\left(u_k,z_{u_k} \right)_2&=\sum_{i=1}^{n}\left(T_{a_k^i}\bar{u}, z_{u_k}\right)_2+o_k(1) =\sum_{i=1}^{n}\left(\bar{u},T_{-a_k^i}z_{u_k} \right)+o_k(1)\\
	&=\sum_{i=1}^{n}\left(T_{-a_k^i}z_{u_k}, \bar{u}\right)+o_k(1)=\sum_{i=1}^{n}\left(z_{\bar{u}}, \bar{u}\right)_2+o_k(1) \\
	&=n\left(z_{\bar{u}}, \bar{u}\right)_2+o_k(1).
\end{align*}
This implies that \eqref{eq72} is valid. 

{\bf{Step 4.}} Compute the Morse index of each $u_k$.

If $(\bar{u},z_{\bar{u}})_2<0$, it follows from Lemma \ref{lem5} and \eqref{eq70} that 
\begin{equation*}
	\text{Index} (u_k)=	\text{Index}_f (u_k)-1= n \text{Index}_f(\bar{u})-1=n\left(\text{Index}(\bar{u})+1 \right)-1=n\text{Index}(\bar{u})+n-1. 
\end{equation*}

If $(\bar{u},z_{\bar{u}})_2>0$, it follows from Lemma \ref{lem5} and \eqref{eq70} that
\begin{equation*}
	\text{Index} (u_k)=\text{Index}_f (u_k)=n \text{Index}_f(\bar{u})=n\text{Index}(\bar{u}).
\end{equation*} 
We have established \eqref{eq19}.

{\bf{Step 5.}} If $(f_3)$ holds, then for sufficiently large $k$, we have $\text{Index}(u_k)\geq 1$.

By Lemma \ref{lem4}, $\left\langle B\bar{u},\bar{u}\right\rangle<0.$ Thus $\text{Index}_f(\bar{u})\geq 1$. 
If $(\bar{u},z_{\bar{u}})_2<0$, we have
\[\text{Index} (u_k)=n \text{Index}_f(\bar{u})-1\geq n-1\geq 1. \]
If $(\bar{u},z_{\bar{u}})_2>0$, we have
\[\text{Index} (u_k)=n \text{Index}_f(\bar{u})\geq n\geq 2>1. \]
This completes the proof of Theorem \ref{thm2}.

\end{proof}

\appendix

\section{Proof of Lemma \ref{lem2}} 
In order to prove Lemma \ref{lem2}, we state an easy variant of the classical Br\'ezis--Lieb lemma \cite{BL}.
\begin{lem}[{\cite[Theorem 4.2.7]{Willem}}]\label{lem6}
	Let $\Omega\subset \r^N$ be a domain and $\{u_n\}\subset H^1(\Omega)$ be such that $u_n\rightharpoonup u$ in $H^1(\Omega)$ and $u_n$ converges to $u$ almost everywhere in $\Omega$ as $n\to\infty$. Then for every $1<q\leq r\leq \frac{2N}{N-2}$ and $r>2$, 
	\begin{equation*}
		\lim_{n\to\infty}\int_{\Omega}\left||u_n|^{q-1}u_n-|u_n-u|^{q-1}(u_n-u)-|u|^{q-1}u \right|^{\frac{r}{q}}\dif x=0. 
	\end{equation*}
\end{lem}

\begin{lem}\label{lem7}
	Let $\Omega\subset \r^N$ be a domain and $\{u_n\}\subset H^1(\Omega)$ be such that $u_n\rightharpoonup u$ in $H^1(\Omega)$ and $u_n$ converges to $u$ almost everywhere in $\Omega$ as $n\to\infty$. 
	Assume $h\in C(\r,\r)$ and $h(s)=o(s)$ as $s\to 0$, and assume that $|h(s)|\leq C(1+|s|^q)$ for any $t\in\r$, where $q\in (1,\frac{N+2}{N-2})$ and $C>0$. Then for any $r\in [q+1,\frac{2N}{N-2}]$, 
	\begin{equation*}
		\lim_{n\to\infty}\int_{\Omega}\left|H(u_n)-H(u_n-u)-H(u) \right|^{\frac{r}{q+1}}\dif x=0, 
	\end{equation*}
	where $H(s)=\int_{0}^sh(t)\dif t$.
\end{lem}
The proof is similar to that of \cite[Lemma 2.5]{ZDS}, so we omit the details.

\begin{lem}\label{lem9}
	Let $\mu\in (0,N),s\in (1,\frac{N}{\mu})$ and $\{g_n\}\subset L^1(\r^N)\cap L^s(\r^N)$ be bounded. Assume that $g_n\to 0$ in $L^s(\Omega)$ for every bounded domain $\Omega\subset \r^N$. Then, up to a subsequence if necessary, $(I_\mu\ast g_n)(x)\to 0$ a.e. in $\r^N$ as $n\to\infty$.
\end{lem}
\begin{proof}
	Let $k\in \mathbb{N}^+$ be fixed. For any small $\epsilon>0$, there exists $K=K(\epsilon)>k$ such that 
	\begin{equation*}
		\int_{\mathbb{R}^{N}\setminus B_{K}(x)}\dfrac{C_{N,\mu}|g_n(y)|}{|x-y|^{N-\mu}}\dif y\leq \epsilon\qquad \text{for all}\quad x\in \r^N,
	\end{equation*}
	where $B_K(x):=\{z\in \r^N: |z-x|<K\}$.
	Note that $B_K(x)\subset B_{2K}(0)$ for all $x\in B_K(0)$ and $g_n\chi_{B_{2K}(0)}\in L^s(\r^N)$. It follows from Remark \ref{rem2} that 
	\begin{equation*}
		\left\| I_\mu\ast (|g_n|\chi_{B_{2K}(0)})\right\|_{L^{\frac{Ns}{N-\mu s}}(\r^N)}\leq C(s,N,\mu)\|g_n\|_{L^s(B_{2K}(0))}.
	\end{equation*}
	Since $g_n\to 0$ in $L^s(\Omega)$, we have 
	$I_\mu\ast (|g_n|\chi_{B_{2K}(0)})\to 0$ in $L^{\frac{Ns}{N-\mu s}}(\r^N)$ and a.e. in $B_K(0)$ as $n\to\infty$. Thus, for almost every $x\in B_K(0)$, we obtain
	\begin{align*}
		\limsup_{n\to\infty}\left|(I_\mu\ast g_n)(x) \right| &\leq \limsup_{n\to\infty}\int_{\mathbb{R}^{N}\setminus B_{K}(x)}\dfrac{C_{N,\mu}|g_n(y)|}{|x-y|^{N-\mu}}\dif y+\limsup_{n\to\infty}\int_{ B_{K}(x)}\dfrac{C_{N,\mu}|g_n(y)|}{|x-y|^{N-\mu}}\dif y\\
		&\leq \epsilon+\limsup_{n\to\infty}\int_{ B_{2K}(0)}\dfrac{C_{N,\mu}|g_n(y)|}{|x-y|^{N-\mu}}\dif y\\
		&=\epsilon+\limsup_{n\to\infty}\left[I_\mu\ast (|g_n|\chi_{B_{2K}(0)}) \right](x) \\
		&=2\epsilon.
	\end{align*}
	By the arbitrariness of $\epsilon$, we complete the proof.
\end{proof}

\begin{lem}\label{lem8}
	Assume that $(f_1)$ and $(f_2)$ are satisfied. Let $\mu\in ((N-4)_+,N)$and let $\{u_n\}\subset H^1(\r^N)$ be such that $u_n\rightharpoonup u$ in $H^1(\r^N)$ and $u_n$ converges to $u$ almost everywhere in $\r^N$ as $n\to\infty$.  Then 
	\begin{equation*}
		\intrn \left|f(u_n)-f(u_n-u)-f(u)\right|^{\frac{2N}{N+\mu}}|\var|^{\frac{2N}{N+\mu}} \dif x=o_n(1)\|\var\|^{\frac{2N}{N+\mu}},
	\end{equation*}
	where $o_n(1)\to0$ uniformly in $\var\in C^\infty_0(\r^N)$ as $n\to\infty$. 
\end{lem}
\begin{proof}
	For any fixed $\epsilon\in(0,1)$, there exists $s_0=s_0(\epsilon)\in (0,1)$ such that $|f(t)|\leq \epsilon|t|$ for all $|t|\leq 2s_0$. Choose $s_1=s_1(\epsilon)>2$ such that $|f(t)|\leq \epsilon|t|^{\frac{2+\mu}{N-2}}$ for all $|t|\geq s_1-1$. Moreover, there exists $\delta=\delta(\epsilon)\in (0,s_0)$ such that 
	\[|f(t_1)-f(t_2)|\leq s_0\epsilon\qquad \text{for all }\quad |t_1-t_2|\leq \delta,\quad |t_1|,|t_2|\leq s_1+1. \]
	For the $\epsilon>0$ given above, there exists $C(\epsilon)>0$ such that 
	\begin{equation}\label{eqA2}
		|f(t)|\leq \epsilon |t|^{\frac{2+\mu}{N-2}}+C(\epsilon)|t| \qquad \text{for all}\quad t\in \r.
	\end{equation}
	Since $\mu\in ((N-4)_+,N)$, we have
	\[2<\dfrac{4N}{N+\mu}<\dfrac{2N}{N-2}.\]
	Therefore,  there exists $R=R(\epsilon)>0$ such that 
	\begin{equation}\label{eqA1}
		2^{\frac{2N}{N+\mu}-1}C(\epsilon)^{\frac{2N}{N+\mu}}\left(\int_{\r^N\setminus B_R}|u|^{\frac{4N}{N+\mu}}\dif x \right)^{\frac{1}{2}}\leq \epsilon. 
	\end{equation}
	Combining \eqref{eqA1} and \eqref{eqA2}, we obtain
	\begin{align}\label{eqA3}
		\int_{\r^N\setminus B_R}\left|f(u) \right|^{\frac{2N}{N+\mu}}|\phi|^{\frac{2N}{N+\mu}}\dif x&\leq  \int_{\r^N\setminus B_R}\left|\epsilon |u|^{\frac{2+\mu}{N-2}
		} +C(\epsilon)|u|\right|^{\frac{2N}{N+\mu}}|\phi|^{\frac{2N}{N+\mu}}\dif x\nonumber\\
		&\leq 2^{\frac{2N}{N+\mu}-1} \int_{\r^N\setminus B_R}\epsilon|u|^{\frac{2+\mu}{N-2}\frac{2N}{N+\mu}}|\phi|^{\frac{2N}{N+\mu}}+C(\epsilon)^{\frac{2N}{N+\mu}}|u|^{\frac{2N}{N+\mu}} |\phi|^{\frac{2N}{N+\mu}}\dif x\nonumber\\
		&\leq 2^{\frac{2N}{N+\mu}-1}\epsilon\left( \int_{\r^N\setminus B_R}|u|^{\frac{2N}{N-2}}\dif x\right) ^{\frac{2+\mu}{N+\mu}}\left(\int_{\r^N\setminus B_R}|\phi|^{\frac{2N}{N-2}}\dif x \right)^{\frac{N-2}{N+\mu}} \nonumber\\
		&\quad +2^{\frac{2N}{N+\mu}-1}C(\epsilon)^{\frac{2N}{N+\mu}}\left(\int_{\r^N\setminus B_R}|u|^{\frac{4N}{N+\mu}}\dif x \right)^{\frac{1}{2}} \left(\int_{\r^N\setminus B_R}|\phi|^{\frac{4N}{N+\mu}}\dif x \right)^{\frac{1}{2}}\nonumber\\
		&\leq C\epsilon \|\phi\|^{\frac{2N}{N+\mu}},
	\end{align}
	where $C$ denotes a positive constant (independent of $\epsilon$) which may change from line to line and $\phi\in C_0^\infty(\r^N)$. Note that
	\begin{equation*}
		\r^N\setminus B_R=\left\lbrace \left(\r^N\setminus B_R \right)\bigcap \{x:|u(x)|\leq \delta\} \right\rbrace \bigcup \left\lbrace \left(\r^N\setminus B_R \right)\bigcap \{x:|u(x)|\geq \delta\} \right\rbrace =A_n\bigcup B_n\bigcup C_n\bigcup D,
	\end{equation*}
	where 
	\begin{align*}
	&A_n:=\left\lbrace x\in\left( \r^N\setminus B_R \right)\bigcap \{x:|u(x)|\leq \delta\}: |u_n(x)|\leq s_0\right\rbrace, \\
	&B_n:=\left\lbrace x\in\left( \r^N\setminus B_R \right)\bigcap \{x:|u(x)|\leq \delta\}: |u_n(x)|\geq s_1\right\rbrace,\\
	&C_n:=\left\lbrace x\in\left( \r^N\setminus B_R \right)\bigcap \{x:|u(x)|\leq \delta\}: s_0\leq |u_n(x)|\leq s_1\right\rbrace,\\
	&D:=\left(\r^N\setminus B_R \right)\bigcap \{x:|u(x)|\geq \delta\} .
	\end{align*}
	Thus
	\begin{align}\label{eqA4}
		\int_{A_n}\left|f(u_n)-f(u_n-u) \right|^{\frac{2N}{N+\mu}}|\phi|^ {\frac{2N}{N+\mu}}\dif x&\leq \epsilon\int_{A_n}\left( |u_n|+|u_n-u|\right) ^{\frac{2N}{N+\mu}}|\phi|^ {\frac{2N}{N+\mu}}\dif x\nonumber\\
		&\leq 2^{\frac{2N}{N+\mu}-1}\epsilon\int_{A_n}|u_n\phi|^{\frac{2N}{N+\mu}}+|(u_n-u)\phi|^{\frac{2N}{N+\mu}}\dif x\nonumber\\
		&=2^{\frac{2N}{N+\mu}-1}\epsilon\left( \intrn |u_n|^{\frac{4N}{N+\mu}}\dif x\right) ^{\frac{1}{2}}\left(\intrn |\phi|^{\frac{4N}{N+\mu}} \right)^{\frac{1}{2}} \nonumber\\
		&\quad +2^{\frac{2N}{N+\mu}-1}\epsilon\left( \intrn |u_n-u|^{\frac{4N}{N+\mu}}\dif x\right) ^{\frac{1}{2}}\left(\intrn |\phi|^{\frac{4N}{N+\mu}} \right)^{\frac{1}{2}} \nonumber\\
		&\leq C\epsilon \|\phi\|^{\frac{2N}{N+\mu}},
	\end{align}
	\begin{align}\label{eqA5}
		\int_{B_n}\left|f(u_n)-f(u_n-u) \right|^{\frac{2N}{N+\mu}}|\phi|^ {\frac{2N}{N+\mu}}\dif x&\leq \epsilon\int_{B_n}\left( |u_n|^{\frac{2+\mu}{N-2}}+|u_n-u|^{\frac{2+\mu}{N-2}}\right) ^{\frac{2N}{N+\mu}}|\phi|^ {\frac{2N}{N+\mu}}\dif x\nonumber\\
		&\leq 2^{\frac{2N}{N+\mu}-1}\epsilon\int_{B_n}\left(|u_n|^{\frac{2+\mu}{N-2}\frac{2N}{N+\mu}}+|u_n-u|^{\frac{2+\mu}{N-2}\frac{2N}{N+\mu}} \right)|\phi|^{\frac{2N}{N+\mu}}\dif x \nonumber\\
		&\leq2^{\frac{2N}{N+\mu}-1}\epsilon \left( \intrn |u_n|^{\frac{2N}{N-2}}\dif x\right) ^{\frac{2+\mu}{N+\mu}}\left(\intrn |\phi|^{\frac{2N}{N-2}} \dif x\right)^{\frac{N-2}{N+\mu}} \nonumber\\
		&\quad +2^{\frac{2N}{N+\mu}-1}\epsilon\left( \intrn |u_n-u|^{\frac{2N}{N-2}}\dif x\right) ^{\frac{2+\mu}{N+\mu}}\left(\intrn |\phi|^{\frac{2N}{N-2}} \dif x\right)^{\frac{N-2}{N+\mu}}\nonumber\\
		&\leq C\epsilon \|\phi\|^{\frac{2N}{N+\mu}},
	\end{align}
	and 
	\begin{equation}\label{eqA6}
		\int_{C_n}\left|f(u_n)-f(u_n-u) \right|^{\frac{2N}{N+\mu}}|\phi|^ {\frac{2N}{N+\mu}}\dif x\leq(s_0\epsilon)^{\frac{2N}{N+\mu}}\int_{C_n}|\phi|^ {\frac{2N}{N+\mu}}\dif x\leq C\epsilon \|\phi\|^{\frac{2N}{N+\mu}}.
	\end{equation}
	It follows from \eqref{eqA2} that 
	\begin{equation}\label{eqA7}
		\left|f(u_n)-f(u_n-u) \right|^{\frac{2N}{N+\mu}}\leq \epsilon \left(|u_n|^{\frac{2+\mu}{N-2}\frac{2N}{N+\mu}}+|u_n-u|^{\frac{2+\mu}{N-2}\frac{2N}{N+\mu}} \right)+C(\epsilon)\left(|u_n|^{\frac{2N}{N+\mu}}+|u_n-u|^{\frac{2N}{N+\mu}} \right).   
	\end{equation}
	Since $\mu\in ((N-4)_+,N)$ and $|D|\to 0$ as $R\to\infty$, there exists $R=R(\epsilon)$ sufficiently large that 
	\[C(\epsilon)|D|^{\frac{\mu+4-N}{N+\mu}}\leq \epsilon. \]
	Therefore
	\begin{align}\label{eqA8}
		C(\epsilon)\int_D\left(|u_n|^{\frac{2N}{N+\mu}}+|u_n-u|^{\frac{2N}{N+\mu}} \right)|\phi|^{\frac{2N}{N+\mu}}\dif x&\leq C(\epsilon)|D|^{\frac{\mu+4-N}{N+\mu}}\left( \intrn |u_n|^{\frac{2N}{N-2}}\dif x\right) ^{\frac{N-2}{N+\mu}}\left(\intrn |\phi|^{\frac{2N}{N-2}} \right)^{\frac{N-2}{N+\mu}}\nonumber\\
		&\quad +C(\epsilon)|D|^{\frac{\mu+4-N}{N+\mu}}\left( \intrn |u_n-u|^{\frac{2N}{N-2}}\dif x\right) ^{\frac{N-2}{N+\mu}}\left(\intrn |\phi|^{\frac{2N}{N-2}} \right)^{\frac{N-2}{N+\mu}}\nonumber\\
		&\leq CC(\epsilon)|D|^{\frac{\mu+4-N}{N+\mu}}\|\phi\|^{\frac{2N}{N+\mu}}\nonumber\\
		&\leq C\epsilon\|\phi\|^{\frac{2N}{N+\mu}}.
	\end{align}
Combining \eqref{eqA7} and \eqref{eqA8}, we obtain
\begin{align}\label{eqA9}
	\int_{D}\left|f(u_n)-f(u_n-u) \right|^{\frac{2N}{N+\mu}}|\phi|^ {\frac{2N}{N+\mu}}\dif x&\leq\epsilon\left(\int_{D}|u_n|^{\frac{2N}{N-2}}\dif x\right)^{\frac{2+\mu}{N+\mu}}\left(\int_{D}|\phi|^{\frac{2N}{N-2}}\dif x \right)^{\frac{N-2}{N+\mu}}\nonumber\\  
	&\quad +\epsilon\left(\int_{D}|u_n-u|^{\frac{2N}{N-2}}\dif x\right)^{\frac{2+\mu}{N+\mu}}\left(\int_{D}|\phi|^{\frac{2N}{N-2}}\dif x \right)^{\frac{N-2}{N+\mu}}+C\epsilon\|\phi\|^{\frac{2N}{N+\mu}}\nonumber\\
	&\leq C\epsilon\|\phi\|^{\frac{2N}{N+\mu}}.
\end{align}	
It follows from \eqref{eqA3}, \eqref{eqA4}, \eqref{eqA5}, \eqref{eqA6} and \eqref{eqA9} that 
\begin{align}\label{eqA10}
	\int_{\r^N\setminus B_R} \left|f(u_n)-f(u_n-u)-f(u)\right|^{\frac{2N}{N+\mu}}|\phi|^{\frac{2N}{N+\mu}} \dif x&\leq 2^{\frac{2N}{N+\mu}-1}\int_{\r^N\setminus B_R}\left|f(u_n)-f(u_n-u)\right|^{\frac{2N}{N+\mu}}|\phi|^{\frac{2N}{N+\mu}} \dif x \nonumber\\
	&\quad+2^{\frac{2N}{N+\mu}-1}\int_{\r^N\setminus B_R}\left|f(u)\right|^{\frac{2N}{N+\mu}}|\phi|^{\frac{2N}{N+\mu}} \dif x\nonumber\\
	&\leq C\epsilon\|\phi\|^{\frac{2N}{N+\mu}}.
\end{align}	
Since $u_n\rightharpoonup u$ in $H^1(\r^N)$, along a subsequence of $\{u_{n}\}$, we may assume that $u_{n}\to u$ strongly in $L^{\frac{4N}{N+\mu}}(B_R)$ and there exists $w\in L^{\frac{4N}{N+\mu}}(B_R)$ such that $|u_n(x)|,|u(x)|\leq |w(x)|$ almost everywhere on $B_R$. Thus, 
\begin{align}\label{eqA11}
	\int_{B_{R}}\left|f(u_n-u) \right|^{\frac{2N}{N+\mu}}|\phi|^ {\frac{2N}{N+\mu}}\dif x&\leq 2^{\frac{2N}{N+\mu}-1}\epsilon \int_{B_R}|u_n-u|^{\frac{2+\mu}{N-2}\frac{2N}{N+\mu}}|\phi|^ {\frac{2N}{N+\mu}}\dif x\nonumber\\
	&\quad +2^{\frac{2N}{N+\mu}-1}C(\epsilon) \int_{B_R}|u_n-u|^{\frac{2N}{N+\mu}}|\phi|^{\frac{2N}{N+\mu}}\dif x\nonumber\\
	&\leq 2^{\frac{2N}{N+\mu}-1}\epsilon\left( \int_{B_{R}}|u_n-u|^{\frac{2N}{N-2}}\dif x\right) ^{\frac{2+\mu}{N+\mu}}\left(\int_{B_{R}}|\phi|^{\frac{2N}{N-2}}\dif x \right) ^{\frac{N-2}{N+\mu}}\nonumber\\
	&\quad +2^{\frac{2N}{N+\mu}-1}C(\epsilon)\left( \int_{B_R}|u_n-u|^{\frac{4N}{N+\mu}}\dif x\right) ^{\frac{1}{2}}\left(\int_{B_R}|\phi|^{\frac{4N}{N+\mu}} \right)^{\frac{1}{2}} \nonumber\\
	&\leq 2^{\frac{2N}{N+\mu}-1}\epsilon C\|\phi\|^{\frac{2N}{N+\mu}}+C2^{\frac{2N}{N+\mu}-1}\epsilon\|\phi\|^{\frac{2N}{N+\mu}}\nonumber\\
	&\leq C\epsilon\|\phi\|^{\frac{2N}{N+\mu}}
\end{align}
for $n$ large enough. Let $E_n:=\left\lbrace x\in B_R:|u_n(x)-u(x)|\geq 1\right\rbrace$. It follows from \eqref{eqA2} that 
\begin{equation}\label{eqA12}
\left|f(u_n)-f(u) \right|^{\frac{2N}{N+\mu}}\leq \epsilon \left(|u_n|^{\frac{2+\mu}{N-2}\frac{2N}{N+\mu}}+|u|^{\frac{2+\mu}{N-2}\frac{2N}{N+\mu}} \right)+C(\epsilon)\left(|u_n|^{\frac{2N}{N+\mu}}+|u|^{\frac{2N}{N+\mu}} \right).   
\end{equation}	
On the other hand, we see that $\left|\left\lbrace x:|u(x)|\geq L \right\rbrace  \right|\to 0 $ as $L\to\infty$. Thus, as above, there exists $L=L(\epsilon)>0$ such that 
\begin{equation}\label{eqA13}
	\int_{F_n}\left|f(u_n)-f(u) \right|^{\frac{2N}{N+\mu}}|\phi|^{\frac{2N}{N+\mu}}\dif x\leq C\epsilon\|\phi\|^{\frac{2N}{N+\mu}},
\end{equation}
where $F_n:=\left\lbrace x\in B_R\setminus E_n:|u(x)|\geq L\right\rbrace$. Note that
\[B_R=E_n\bigcup\left(B_R\setminus E_n\right)=E_n\bigcup F_n\bigcup G_n,\]
where $G_n:=\left\lbrace x\in B_R\setminus E_n:|u(x)|\leq L\right\rbrace$. Thus, for almost every $x\in G_n$, we obtain $|u_n(x)|\leq L+1$ and $|u(x)|\leq L$. Since $f$ is uniformly continuous on $[-L-1, L+1]$ and $u_n(x) \to u(x)$ almost everywhere on $B_R$, we have $f(u_n(x)) \to f(u(x))$ almost everywhere on $G_n$ and $|E_n|\to 0$ as $n\to\infty$. Moreover, 
\[\left|f(u_n)-f(u) \right|^{\frac{2N}{N+\mu}}|\phi|^{\frac{2N}{N+\mu}}\leq C|\phi|^{\frac{2N}{N+\mu}},\qquad \text{for all}\quad x\in G_n. \]
By the Lebesgue dominated convergence theorem, we have
\begin{equation}\label{eqA14}
	\int_{G_n}\left|f(u_n)-f(u) \right|^{\frac{2N}{N+\mu}}|\phi|^{\frac{2N}{N+\mu}}\dif x=o_n(1)\|\phi\|^{\frac{2N}{N+\mu}},
\end{equation}
where $o_n(1)\to0$ uniformly in $\phi\in C^\infty_0(\r^N)$ as $n\to\infty$. According to \eqref{eqA12}, 
\begin{align}\label{eqA15}
	\int_{E_n}\left|f(u_n)-f(u) \right|^{\frac{2N}{N+\mu}}|\phi|^{\frac{2N}{N+\mu}}\dif x&\leq \epsilon \int_{E_n}\left(|u_n|^{\frac{2+\mu}{N-2}\frac{2N}{N+\mu}}+|u|^{\frac{2+\mu}{N-2}\frac{2N}{N+\mu}} \right)|\phi|^{\frac{2N}{N+\mu}}\dif x\nonumber\\
	&\quad +C(\epsilon)\int_{E_n}\left(|u_n|^{\frac{2N}{N+\mu}}+|u|^{\frac{2N}{N+\mu}} \right)|\phi|^{\frac{2N}{N+\mu}}\dif x\nonumber\\
	&\leq\epsilon\left[ \left( \int_{E_n}|u_n|^{\frac{2N}{N-2}}\dif x\right)^{\frac{2+\mu}{N+\mu}}+\left( \int_{E_n}|u|^{\frac{2N}{N-2}}\dif x\right)^{\frac{2+\mu}{N+\mu}}\right] \left( \int_{E_n}|\phi|^{\frac{2N}{N-2}}\dif x\right)^{\frac{N-2}{N+\mu}} \nonumber\\
	&\quad +2C(\epsilon)\int_{E_n}|w|^{\frac{2N}{N+\mu}} |\phi|^{\frac{2N}{N+\mu}}\dif x\nonumber\\
	&\leq C\epsilon \|\phi\|^{\frac{2N}{N+\mu}}+2C(\epsilon)\left( \int_{E_n}|w|^{\frac{4N}{N+\mu}}\dif x\right) ^{\frac{1}{2}}\left(\int_{\r^N}  |\phi|^{\frac{4N}{N+\mu}}\dif x\right)^{\frac{1}{2}} \nonumber\\
	&\leq C\epsilon \|\phi\|^{\frac{2N}{N+\mu}}
\end{align}
for $n$ large enough. The last step uses the fact that $|E_n| \to 0$ as $n \to \infty$. Combining \eqref{eqA15}, \eqref{eqA14} and \eqref{eqA13}, we have 
\begin{equation}\label{eqA16}
	\int_{B_R}\left|f(u_n)-f(u) \right|^{\frac{2N}{N+\mu}}|\phi|^{\frac{2N}{N+\mu}}\dif x\leq C\epsilon \|\phi\|^{\frac{2N}{N+\mu}}
\end{equation}
for $n$ large enough. By \eqref{eqA16} and \eqref{eqA11}, 
\begin{align*}
	\int_{B_R} \left|f(u_n)-f(u_n-u)-f(u)\right|^{\frac{2N}{N+\mu}}|\phi|^{\frac{2N}{N+\mu}} \dif x&\leq 2^{\frac{2N}{N+\mu}-1}\int_{ B_R}\left( \left|f(u_n)-f(u)\right|^{\frac{2N}{N+\mu}}+\left|f(u_n-u)\right|^{\frac{2N}{N+\mu}}\right) |\phi|^{\frac{2N}{N+\mu}} \dif x \nonumber\\
	&\leq C\epsilon\|\phi\|^{\frac{2N}{N+\mu}}
\end{align*}
for $n$ large enough. Combining this with \eqref{eqA10}, we have 
\begin{equation*}
	\limsup_{n\to\infty}\dfrac{\intrn \left|f(u_n)-f(u_n-u)-f(u)\right|^{\frac{2N}{N+\mu}}|\var|^{\frac{2N}{N+\mu}} \dif x}{\|\phi\|^{\frac{2N}{N+\mu}}}
	\leq  C\epsilon
\end{equation*}
for all $\phi\in C_0^\infty(\r^N)\setminus\{0\}$, where $C$ denotes a positive constant (independent of $\epsilon$). Letting $\epsilon\to0^+$, we complete the proof.
\end{proof}

 \begin{proof}[Proof of Lemma \ref{lem2}]
 	Fix some $p\in (2,\frac{2N}{N-2})$. By $(f_1)$ and $(f_2)$, for every $\va>0$, there exists $C_\va>0$ such that for every $s\in \r$, 
 	\begin{equation}\label{eq20}
 	|F(s)|^{\frac{2N}{N+\mu}}\leq \va\left( |s|^2+|s|^{\frac{2N}{N-2}}\right)+C_\va|s|^p. 
 	\end{equation}
 	Since $\{u_n\}$ is a bounded sequence in $H^1(\r^N)$, we may pass to a subsequence and assume that $u_n\to u$ almost everywhere on $\r^N$ as $n\to\infty$. Thus, $F(u_n)-F(u_n-u)\to F(u)$ almost everywhere on $\r^N$ as $n\to\infty$.
 	Moreover, according to \eqref{eq20} and the Sobolev embedding theorem, we conclude that $\{F(u_n)\}$ and $\{F(u_n-u)\}$ are bounded in $L^{\frac{2N}{N+\mu}}(\r^N)$. By Minkowski's inequality, $\{F(u_n)-F(u_n-u)\}$ is bounded in $L^{\frac{2N}{N+\mu}}(\r^N)$. We deduce from the classical Br\'ezis--Lieb lemma (see {\cite[Theorem 4.2.7 ]{Willem}}) that $F(u_n)-F(u_n-u)\to F(u)$ strongly in $L^{\frac{2N}{N+\mu}}(\r^N)$. Lemma \ref{lem1} ensures that 
 	\begin{equation}\label{eq21}
 	I_{\mu}\ast \left( F(u_n)-F(u_n-u)\right) \to I_{\mu}\ast F(u) \quad \text{in}\quad L^{\frac{2N}{N+\mu}}(\r^N)
 	\end{equation}
 	as $n\to\infty$. It follows from Lemma \ref{lem3} that $F(u_n-u)\rightharpoonup 0$ in $L^{\frac{2N}{N+\mu}}(\r^N)$. Therefore 
 	\begin{equation}\label{eq22}
 	\intrn \left( I_{\mu}\ast \left( F(u_n)-F(u_n-u)\right)\right) F(u_n-u)\dif x=o_n(1).
 	\end{equation}
 	Combining \eqref{eq21} and \eqref{eq22}, we have
 	\begin{align*}
 	J(u_n)-J(u_n-u)&=\dfrac{1}{2}\intrn (I_{\mu}\ast F(u_n)) F(u_n)\dif x-\dfrac{1}{2}\intrn(I_{\mu}\ast F(u_n-u))F(u_n-u)\dif x\\
 	&=\dfrac{1}{2}\intrn \left(I_{\mu}\ast (F(u_n)-F(u_n-u)) \right) (F(u_n)-F(u_n-u))\dif x\\
 	&\quad +\intrn \left(I_{\mu}\ast (F(u_n)-F(u_n-u)) \right)F(u_n-u)\dif x\\
 	&=\dfrac{1}{2}\intrn \left(I_{\mu}\ast F(u) \right) F(u)\dif x +o_n(1)\\
 	&=J(u)+o_n(1).
 	\end{align*}
 	
 	 We next check that 
 	\begin{equation}\label{eq78}
 		\intrn [I_\mu\ast F(u_n)]f(u_n)\phi\dif x-\intrn [I_\mu\ast F(u_n-u)]f(u_n-u)\phi\dif x=\intrn [I_\mu\ast F(u)]f(u)\phi\dif x+o_n(1)\|\phi\|,
 	\end{equation}
 	where $o_n(1)\to0$ uniformly in $\phi\in C^\infty_0(\r^N)$ as $n\to\infty$. By Lemma \ref{lem1}, Lemma \ref{lem8} and \eqref{eq20}, 
 	\begin{equation*}
 		\intrn (I_\mu\ast F(u_n))\left[f(u_n)-f(u_n-u)-f(u) \right]\phi\dif x=o_n(1)\|\phi\|. 
 	\end{equation*}
 	Indeed, 
 	\begin{align*}
 		\left|	\intrn (I_\mu\ast F(u_n))\left[f(u_n)-f(u_n-u)-f(u) \right]\phi\dif x \right| &\leq C\left( \intrn \left|f(u_n)-f(u_n-u)-f(u) \right|^{\frac{2N}{N+\mu}} |\phi|^{\frac{2N}{N+\mu}}\dif x\right)^{\frac{N+\mu}{2N}}\nonumber\\
 		&\quad \cdot\left(\intrn |F(u_n)|^{\frac{2N}{N+\mu}}\right)^{\frac{N+\mu}{2N}}\nonumber\\
 		&\leq o_n(1)\|\phi\|\left(\intrn \va\left( |u_n|^2+|u_n|^{\frac{2N}{N-2}}\right)+C_\va|u_n|^p\dif x \right)^{\frac{N+\mu}{2N}}\nonumber\\
 		&\leq  o_n(1)\|\phi\|,
 	\end{align*}
 	where $o_n(1)\to0$ uniformly in $\phi\in C^\infty_0(\r^N)$ as $n\to\infty$. By arguments similar to those above, it is easy to show that
 	\begin{equation}\label{eqA18}
 	\intrn (I_\mu\ast F(u_n-u))\left[f(u_n)-f(u_n-u)-f(u) \right]\phi\dif x=o_n(1)\|\phi\|, 
 	\end{equation}
 	and 
 	\begin{equation}\label{eqA19}
 	\intrn (I_\mu\ast F(u))\left[f(u_n)-f(u_n-u)-f(u) \right]\phi\dif x=o_n(1)\|\phi\|.
 	\end{equation}
 	
 	We claim that 
 	\begin{equation}\label{eqA20}
 		\intrn \left[ I_\mu \ast \left( F(u_n)-F(u_n-u)-F(u)\right) \right]f(u_n)\phi\dif x=o_n(1)\|\phi\|. 
 	\end{equation}
 	In fact,  by $(f_1)$ and $(f_2)$, there exist $\delta\in(0,1)$ and $C(\delta)>0$ such that $|f(t)|\leq |t|$ whenever $|t|\leq\delta$ and  $|f(t)|\leq C(\delta)|t|^{\frac{2+\mu}{N-2}}$ whenever $|t|\geq\delta$.  Thus
 	\begin{align}\label{eqA22}
 		\intrn \left| f(u_n)\phi\right| ^{\frac{2N}{N+\mu}}\dif x&\leq \int_{\left\lbrace x\in\r^N: |u_n(x)|\leq\delta \right\rbrace}|u_n|^{\frac{2N}{N+\mu}}|\phi|^{\frac{2N}{N+\mu}}\dif x+C(\delta)\int_{\left\lbrace x\in\r^N: |u_n(x)|\geq\delta \right\rbrace}|u_n|^{\frac{2+\mu}{N-2}\frac{2N}{N+\mu}}|\phi|^{\frac{2N}{N+\mu}}\dif x\nonumber\\
 		&\leq \left( \intrn |u_n|^{\frac{4N}{N+\mu}}\dif x\right) ^{\frac{1}{2}}\left(\intrn |\phi|^{\frac{4N}{N+\mu}}\dif x \right)^{\frac{1}{2}}+C(\delta)\left( \intrn |u_n|^{\frac{2N}{N-2}} \dif x\right) ^{\frac{2+\mu}{N+\mu}}\left(\intrn |\phi|^{\frac{2N}{N-2}}\dif x \right)^{\frac{N-2}{N+\mu}} \nonumber\\
 		&\leq C\|\phi\|^{\frac{2N}{N+\mu}},
 	\end{align}
 	 where $C=C(N,\mu,\delta)$ denotes a positive constant (independent of $n$). Since $\mu>N-4$, we may apply Lemma \ref{lem7} with $h=f$, $q=\frac{2+\mu}{N-2}$, and $r=\frac{2N}{N-2}$ to obtain
 	 \begin{equation}\label{eqA21}
 	 	\intrn \left| F(u_n)-F(u_n-u)- F(u)\right| ^{\frac{2N}{N+\mu}}\dif x=o_n(1).
 	 \end{equation}
 	Combining Lemma \ref{lem1}, \eqref{eqA21} and \eqref{eqA22}, we have 
 	\begin{align*}
 		\left| \intrn \left[ I_\mu \ast \left( F(u_n)-F(u_n-u)-F(u)\right) \right]f(u_n)\phi\dif x\right|& \leq C\left(\intrn \left| F(u_n)-F(u_n-u)-F(u) \right|^{\frac{2N}{N+\mu}}  \right)^{\frac{N+\mu}{2N}}\nonumber\\
 		&\quad \cdot  \left( \intrn \left| f(u_n)\phi\right| ^{\frac{2N}{N+\mu}}\dif x\right) ^{\frac{N+\mu}{2N}}\nonumber\\
 		&\leq o_n(1)\|\phi\|,
 	\end{align*}
 	where $o_n(1)\to0$ uniformly in $\phi\in C^\infty_0(\r^N)$ as $n\to\infty$. By arguments similar to those above, it is easy to show that
 	\begin{equation*}
 		\intrn \left[ I_\mu \ast \left( F(u_n)-F(u_n-u)-F(u)\right) \right]f(u_n-u)\phi\dif x=o_n(1)\|\phi\|,
 	\end{equation*}
 	and 
 	\begin{equation*}
 		\intrn \left[ I_\mu \ast \left( F(u_n)-F(u_n-u)-F(u)\right) \right]f(u)\phi\dif x=o_n(1)\|\phi\|.
 	\end{equation*}
 	Clearly, it follows from \eqref{eqA18} and \eqref{eqA19} that 
 	\begin{align*}
 	&\intrn (I_\mu\ast F(u_n-u))\left[f(u_n-u)+f(u) \right]\phi\dif x=o_n(1)\|\phi\|+\intrn  (I_\mu\ast F(u_n-u))f(u_n)\phi\dif x,\\
 	&\intrn (I_\mu\ast F(u))\left[f(u_n-u)+f(u) \right]\phi\dif x=o_n(1)\|\phi\|+\intrn (I_\mu\ast F(u))f(u_n)\phi\dif x.
 	\end{align*}
 	Combining these identities with \eqref{eqA20}, we have 
 	\begin{align*}
 		\intrn [I_\mu\ast F(u_n)]f(u_n)\phi\dif x&=\intrn \left[ I_\mu \ast \left(F(u_n-u)+F(u)\right) \right]f(u_n)\phi\dif x+o_n(1)\|\phi\|\\
 		&=\intrn (I_\mu\ast F(u_n-u))f(u_n-u) \phi\dif x +\intrn (I_\mu\ast F(u))f(u)\phi\dif x\nonumber\\
 		&\quad +\intrn (I_\mu\ast F(u_n-u))f(u)\phi\dif x+\intrn (I_\mu\ast F(u))f(u_n-u)\phi\dif x+o_n(1)\|\phi\|.
 	\end{align*}
 	Therefore, in order to obtain \eqref{eq78}, it suffices to check
 	\begin{equation}\label{eqA26}
 		\intrn (I_\mu\ast F(u_n-u))f(u)\phi\dif x=o_n(1)\|\phi\|,
 	\end{equation}
 	and 
 	\begin{equation}\label{eqA27}
 		\intrn (I_\mu\ast F(u))f(u_n-u)\phi\dif x=o_n(1)\|\phi\|.
 	\end{equation}
 	Since $\mu\in ((N-4)_+,N)$ and $u_n\rightharpoonup u$ in $H^1(\r^N)$, for $s\in \left( 1,\frac{2N}{N+\mu}\right] \subset (1,\frac{N}{\mu})$, we may pass to a subsequence such that $F(u_n-u)\to 0$ in $L_{\text{loc}}^s(\r^N)$. By Lemma \ref{lem9}, after passing to a further subsequence if necessary, $(I_\mu\ast F(u_n-u))(x)\to 0$ a.e. in $\r^N$ as $n\to\infty$. Taking $s=\frac{2N}{N+\mu}$ and $v=F(u_n-u)$ in Remark \ref{rem2}, we conclude that 
 	\[\sup_{n}\left\| \left| I_\mu\ast F(u_n-u)\right| ^{\frac{2N}{N+2}}\right\|_{L^{\frac{N+2}{N-\mu}}(\r^N)}\leq C(N,\mu)\sup_{n}\|F(u_n-u)\|_{L^{\frac{2N}{N+\mu}}(\r^N)}<\infty.\]
 	By Lemma \ref{lem3}, $\left| I_\mu\ast F(u_n-u)\right| ^{\frac{2N}{N+2}}\rightharpoonup 0$ in $L^{\frac{N+2}{N-\mu}}(\r^N)$. It follows from $|u|^{\frac{2+\mu}{N-2}\frac{2N}{N+2}}\in L^{\frac{N+2}{2+\mu}}(\r^N)$ that 
 	\begin{equation}\label{eqA25}
 		\lim_{n\to\infty}\intrn \left| I_\mu\ast F(u_n-u)\right| ^{\frac{2N}{N+2}}|u|^{\frac{2+\mu}{N-2}\frac{2N}{N+2}}\dif x=0.
 	\end{equation}
 	 By $(f_1)$ and $(f_2)$, for each $\epsilon>0$, there exist $\delta\in(0,1)$ and $C_\epsilon>0$ such that $|f(t)|\leq \epsilon|t|$ whenever $|t|\leq\delta$ and  $|f(t)|\leq C_{\epsilon}|t|^{\frac{2+\mu}{N-2}}$ whenever $|t|\geq\delta$. According to \eqref{eqA25} and H\"older's inequality, we have 
 	 \begin{align*}
 	 	\left|\intrn (I_\mu\ast F(u_n-u))f(u)\phi\dif x \right|&\leq \epsilon \int_{\{x\in\r^N: |u(x)|\leq\delta\}} (I_\mu\ast F(u_n-u))|u||\phi|\dif x\nonumber\\
 	 	&\quad +C_{\epsilon}\int_{\{x\in\r^N: |u(x)|\geq\delta\}} (I_\mu\ast F(u_n-u))|u|^{\frac{2+\mu}{N-2}}|\phi|\dif x\nonumber\\
 	 	&\leq \epsilon \|F(u_n-u)\|_{L^{\frac{2N}{N+\mu}}(\r^N)}\left(\int_{\{x\in\r^N: |u(x)|\leq\delta\}} |u\phi|^{\frac{2N}{N+\mu}}\dif x\right)^{\frac{N+\mu}{2N}}\nonumber\\
 	 	&\quad + C_{\epsilon}\left( \intrn\left| I_\mu\ast F(u_n-u)\right| ^{\frac{2N}{N+2}}|u|^{\frac{2+\mu}{N-2}\frac{2N}{N+2}}\dif x\right) ^{\frac{N+2}{2N}}\left(\intrn |\phi|^{\frac{2N}{N-2}}\dif x \right) ^{\frac{N-2}{2N}}\nonumber\\
 	 	&\leq (C\epsilon +o_n(1)C_\epsilon)\|\phi\|.
 	 \end{align*}
 	 Thus
 	 \begin{equation*}
 	 	\limsup_{n\to\infty}\dfrac{\left|\intrn (I_\mu\ast F(u_n-u))f(u)\phi\dif x \right|}{\|\phi\|}\leq C\epsilon 
 	 \end{equation*}
 	 for all $\phi\in C_0^\infty(\r^N)\setminus\{0\}$, where $C$ denotes a positive constant (independent of $\epsilon$). Letting $\epsilon\to0^+$, we obtain \eqref{eqA26}. Since the proof of \eqref{eqA27} is similar to that of \eqref{eqA26}, we omit it. The proof of \eqref{eq78} is complete. The proof of the uniform continuity of $\nabla J$ on bounded subsets of $H^1(\r^N)$ is similar. 
 	
 	We next check that
 	\begin{equation}\label{eqA28}
 		\intrn \left( I_\mu\ast \left(f(u_n)\phi \right) \right) f(u_n)\psi\dif x-	\intrn \left( I_\mu\ast \left(f(u_n-u)\phi \right) \right) f(u_n-u)\psi\dif x=	\intrn \left( I_\mu\ast \left(f(u)\phi \right) \right) f(u)\psi\dif x+o_n(1)\|\phi\|\|\psi\|,
 	\end{equation}
 	and 
 	\begin{equation}\label{eqA29}
 	\intrn \left( I_\mu\ast F(u_n)\right) f^{\prime} (u_n)\phi\psi\dif x-\intrn \left( I_\mu\ast F(u_n-u)\right) f^{\prime}(u_n-u)\phi \psi\dif x=	\intrn \left( I_\mu\ast F(u) \right) f^{\prime}(u)\phi\psi\dif x+o_n(1)\|\phi\|\|\psi\|,
 	\end{equation}
   	where $o_n(1)\to0$ uniformly in $\phi,\psi\in C^\infty_0(\r^N)$ as $n\to\infty$. 
    Let
    \begin{equation*}
    	A_n(\phi,\psi)=\intrn \left( I_\mu\ast \left(f(u_n)\phi \right) \right) f(u_n)\psi\dif x-\intrn \left( I_\mu\ast \left(f(u_n-u)\phi \right) \right) f(u_n-u)\psi\dif x-\intrn \left( I_\mu\ast \left(f(u)\phi \right) \right) f(u)\psi\dif x.
    \end{equation*}
    Then $$A_n(\phi,\psi)=\sum_{i=1}^{5}T_{i,n},$$ 
    where
    \begin{align*}
    	&T_{1,n}=\intrn \left[I_\mu\ast \left((f(u_n)-f(u_n-u)-f(u))\phi\right)  \right] f(u_n)\psi\dif x,\\
    	&T_{2,n}=\intrn \left[I_\mu\ast \left(f(u_n-u)\phi\right) \right](f(u_n)-f(u_n-u)-f(u)) \psi\dif x,\\
    	&T_{3,n}=\intrn \left[I_\mu\ast \left(f(u)\phi\right) \right](f(u_n)-f(u_n-u)-f(u)) \psi\dif x,\\
    	&T_{4,n}=\intrn \left[I_\mu\ast \left(f(u_n-u)\phi\right) \right]f(u) \psi\dif x,\\
    	&T_{5,n}=\intrn \left[I_\mu\ast \left(f(u)\phi\right) \right]f(u_n-u) \psi\dif x.
    \end{align*}
    According to Lemma \ref{lem1}, Lemma \ref{lem8} and \eqref{eqA22}, we have 
    \begin{align*}
    	|T_{1,n}|\leq C\left( \intrn \left|(f(u_n)-f(u_n-u)-f(u))\phi \right|^{\frac{2N}{N+\mu}}\dif x\right) ^{\frac{N+\mu}{2N}}\cdot \left( \intrn |f(u_n)\psi|^{\frac{2N}{N+\mu}}\dif x \right)^{\frac{N+\mu}{2N}}\leq o_n(1) \|\phi\|\|\psi\|.
    \end{align*}
    By arguments similar to those above, it is easy to show that $|T_{2,n}|\leq o_n(1) \|\phi\|\|\psi\|$ and $|T_{3,n}|\leq o_n(1) \|\phi\|\|\psi\|$.
    The argument used to prove \eqref{eqA3} also gives
   	\[\int_{\r^N\setminus B_R}\left|f(u_n-u) \right|^{\frac{2N}{N+\mu}}|\phi|^{\frac{2N}{N+\mu}}\dif x\leq  C\epsilon \|\phi\|^{\frac{2N}{N+\mu}}.\]
   	Combining this with \eqref{eqA11}, we obtain 
   	\[\left( \int_{\r^N}\left|f(u_n-u) \right|^{\frac{2N}{N+\mu}}|\phi|^{\frac{2N}{N+\mu}}\dif x\right)^{\frac{N+\mu}{2N}} \leq  C\epsilon \|\phi\|. \]
   	It follows from Lemma \ref{lem1} and \eqref{eqA22} (replacing $u_n$ by $u$) that 
   	\begin{equation*}
   		|T_{4,n}|\leq C\left( \int_{\r^N}\left|f(u_n-u) \right|^{\frac{2N}{N+\mu}}|\phi|^{\frac{2N}{N+\mu}}\dif x\right)^{\frac{N+\mu}{2N}}\cdot \left(\int_{\r^N}|f(u)\psi|^{\frac{2N}{N+\mu}} \right)^{\frac{N+\mu}{2N}}\leq C\epsilon\|\phi\|\|\psi\|. 
   	\end{equation*}
   	With a similar calculation, we have $|T_{5,n}|\leq C\epsilon\|\phi\|\|\psi\|$. Thus 
   	\[\limsup_{n\to\infty}\dfrac{|A_n(\phi,\psi)|}{\|\phi\|\|\psi\|}\leq C\epsilon \]
   	for all $\phi,\psi\in C_0^\infty(\r^N)\setminus\{0\}$, where $C$ denotes a positive constant (independent of $\epsilon$). Letting $\epsilon\to0^+$, we obtain \eqref{eqA28}.
   	
   	 Let $p=\frac{4N}{3N-\mu-4}$. Since $\mu\in ((N-4)_+,N)$, we have $p\in (2,\frac{2N}{N-2})$ and $\frac{p}{p-2}=\frac{2N}{\mu-N+4}$. 
   	 For every $\epsilon>0$, using $(f_1)$ and $(f_2)$, we can construct functions $f_{i,\epsilon}\in C^1(\mathbb{R})$ $(i=1,2,3)$ and a constant $C_\epsilon>0$ such that $f=\sum_{i=1}^{3}f_{i,\epsilon}$ and such that 
   	 \begin{equation}\label{eqA31}
   	 	|f^\prime_{1,\epsilon}(s)|\leq \epsilon, \quad |f^\prime_{2,\epsilon}(s)|\leq C_{\epsilon}|s|^{p-2}, \quad\text{and}\quad |f^\prime_{3,\epsilon}(s)|\leq \epsilon|s|^{\frac{\mu-N+4}{N-2}}.
   	 \end{equation}
   	 Since $u_n\rightharpoonup u$ in $H^1(\r^N)$, $\{u_n\}$ is bounded in $H^1(\r^N)$ and therefore also in $L^t(\r^N)$ for $t\in [2,\frac{2N}{N-2}]$. By \eqref{eq20}, we have 
   	 \[\left( \intrn |F(u_n)|^{\frac{2N}{N+\mu}}\dif x\right) ^{\frac{N+\mu}{2N}}\leq \infty. \]
   	 On the other hand, according to \cite[Theorem 1.3]{Ackermann}, we have 
   	 \begin{equation*}
   	 	\left\| f^\prime_{2,\epsilon}(u_n)-f^\prime_{2,\epsilon}(u_n-u)-f^\prime_{2,\epsilon}(u)\right\| _{L^{\frac{p}{p-2}}(\r^N)}=\left\| f^\prime_{2,\epsilon}(u_n)-f^\prime_{2,\epsilon}(u_n-u)-f^\prime_{2,\epsilon}(u)\right\| _{L^{\frac{2N}{\mu-N+4}}(\r^N)}=o_n(1) 
   	 \end{equation*}
   	 as $n\to\infty$. Moreover, according to \eqref{eqA31}, there exists $C>0$, independent of $\epsilon$, such that 
   	 \begin{align*}
   	 	&\left\| f^\prime_{1,\epsilon}(u_n)-f^\prime_{1,\epsilon}(u_n-u)-f^\prime_{1,\epsilon}(u)\right\| _{L^{\infty}(\r^N)}\leq C\epsilon,\\
   	 	&\left\| \left|f^\prime_{3,\epsilon}(u_n)-f^\prime_{3,\epsilon}(u_n-u)-f^\prime_{3,\epsilon}(u) \right|^{\frac{2N}{N+\mu}}\right\|_{L^{\frac{N+\mu}{\mu-N+4}}(\r^N)} \leq C \epsilon.
   	 \end{align*}
   	 In fact, 
   	 \begin{equation*}
   	 	\left\| f^\prime_{1,\epsilon}(u_n)-f^\prime_{1,\epsilon}(u_n-u)-f^\prime_{1,\epsilon}(u)\right\| _{L^{\infty}(\r^N)}\leq \left\| f^\prime_{1,\epsilon}(u_n)\right\| _{L^{\infty}(\r^N)}+\left\| f^\prime_{1,\epsilon}(u_n-u)\right\| _{L^{\infty}(\r^N)}+\left\| f^\prime_{1,\epsilon}(u)\right\| _{L^{\infty}(\r^N)}\leq 3\epsilon.
   	 \end{equation*}
   	 \begin{align*}
   	 	&\left\| \left|f^\prime_{3,\epsilon}(u_n)-f^\prime_{3,\epsilon}(u_n-u)-f^\prime_{3,\epsilon}(u) \right|^{\frac{2N}{N+\mu}}\right\|_{L^{\frac{N+\mu}{\mu-N+4}}(\r^N)}=\left(\intrn\left|f^\prime_{3,\epsilon}(u_n)-f^\prime_{3,\epsilon}(u_n-u)-f^\prime_{3,\epsilon}(u) \right|^{\frac{2N}{\mu-N+4}}\dif x \right)^{\frac{\mu-N+4}{2N}}\nonumber\\
   	 	&\leq C \left(\intrn\left|f^\prime_{3,\epsilon}(u_n)\right|^{\frac{2N}{\mu-N+4}}+\left|f^\prime_{3,\epsilon}(u_n-u)\right|^{\frac{2N}{\mu-N+4}}+\left|f^\prime_{3,\epsilon}(u) \right|^{\frac{2N}{\mu-N+4}}\dif x \right)^{\frac{\mu-N+4}{2N}}\nonumber\\
   	 	&\leq C\epsilon\left(\intrn|u_n|^{\frac{2N}{N-2}}\dif x+\intrn|u_n-u|^{\frac{2N}{N-2}}\dif x+\intrn|u|^{\frac{2N}{N-2}}\dif x \right)^{\frac{\mu-N+4}{2N}}\nonumber\\
   	 	& \leq C\epsilon.
   	 \end{align*}
   	  By Lemma \ref{lem1}, 
   	 \begin{equation}\label{eqA32}
   	 \intrn (I_\mu\ast F(u_n))\left[f^\prime(u_n)-f^\prime(u_n-u)-f^\prime(u) \right]\phi\psi\dif x=o_n(1)\|\phi\|\|\psi\|. 
   	 \end{equation}
   	 Indeed, 
   	 \begin{align*}
   	 	LHS&\leq \intrn (I_\mu\ast(F(u_n)))\left|f^\prime_{1,\epsilon}(u_n)-f^\prime_{1,\epsilon}(u_n-u)-f^\prime_{1,\epsilon}(u) \right||\phi\psi|\dif x\nonumber\\
   	 	&\quad +\intrn (I_\mu\ast(F(u_n)))\left|f^\prime_{2,\epsilon}(u_n)-f^\prime_{2,\epsilon}(u_n-u)-f^\prime_{2,\epsilon}(u) \right||\phi\psi|\dif x\nonumber\\
   	 	&\quad +\intrn (I_\mu\ast(F(u_n)))\left|f^\prime_{3,\epsilon}(u_n)-f^\prime_{3,\epsilon}(u_n-u)-f^\prime_{3,\epsilon}(u) \right||\phi\psi|\dif x\nonumber\\ 
   	 	&\leq C\epsilon \left( \intrn |F(u_n)|^{\frac{2N}{N+\mu}}\dif x\right) ^{\frac{N+\mu}{2N}}\left( \intrn |\phi\psi|^{\frac{2N}{N+\mu}}\dif x\right)^{\frac{N+\mu}{2N}}\nonumber\\
   	 	&\quad +\left(\intrn |F(u_n)|^{\frac{2N}{N+\mu}}\dif x\right) ^{\frac{N+\mu}{2N}}\left(\intrn \left|f^\prime_{2,\epsilon}(u_n)-f^\prime_{2,\epsilon}(u_n-u)-f^\prime_{2,\epsilon}(u) \right|^{\frac{2N}{N+\mu}}|\phi\psi|^{\frac{2N}{N+\mu}}\dif x \right)^{\frac{N+\mu}{2N}}\nonumber\\ 
   	 	&\quad +\left( \intrn |F(u_n)|^{\frac{2N}{N+\mu}}\dif x\right) ^{\frac{N+\mu}{2N}}\left(\intrn \left|f^\prime_{3,\epsilon}(u_n)-f^\prime_{3,\epsilon}(u_n-u)-f^\prime_{3,\epsilon}(u) \right|^{\frac{2N}{N+\mu}}|\phi\psi|^{\frac{2N}{N+\mu}}\dif x \right) ^{\frac{N+\mu}{2N}}\nonumber\\ 
   	 	&\leq C\epsilon \|\phi\|\|\psi\|\nonumber\\
   	 	&\quad +C\left(\intrn \left|f^\prime_{2,\epsilon}(u_n)-f^\prime_{2,\epsilon}(u_n-u)-f^\prime_{2,\epsilon}(u) \right|^{\frac{2N}{\mu-N+4}}\dif x \right)^{\frac{\mu-N+4}{N+\mu}}\left(\intrn |\phi|^{\frac{2N}{N-2}} \dif x\right)^{\frac{N-2}{N+\mu}}\left(\intrn |\psi|^{\frac{2N}{N-2}} \dif x\right)^{\frac{N-2}{N+\mu}} \nonumber\\ 
   	 	&\quad +C\left(\intrn \left|f^\prime_{3,\epsilon}(u_n)-f^\prime_{3,\epsilon}(u_n-u)-f^\prime_{3,\epsilon}(u) \right|^{\frac{2N}{\mu-N+4}}\dif x \right)^{\frac{\mu-N+4}{N+\mu}} \left(\intrn |\phi|^{\frac{N+\mu}{N-2}}\dif x \right)^{\frac{N-2}{N+\mu}}  \left(\intrn |\psi|^{\frac{N+\mu}{N-2}}\dif x \right)^{\frac{N-2}{N+\mu}} \nonumber\\ 
   	 	&\leq  C\epsilon \|\phi\|\|\psi\|+o_n(1)+C\epsilon\|\phi\|\|\psi\|.   
   	 \end{align*}
   	 Thus
   	 \[\limsup_{n\to\infty}\dfrac{\left| \intrn (I_\mu\ast F(u_n))\left[f^\prime(u_n)-f^\prime(u_n-u)-f^\prime(u) \right]\phi\psi\dif x\right| }{\|\phi\|\|\psi\|}\leq C\epsilon.\]
   	 This estimate holds for all $\phi,\psi\in C_0^\infty(\r^N)\setminus\{0\}$, where $C$ denotes a positive constant (independent of $\epsilon$). Letting $\epsilon\to0^+$, we obtain \eqref{eqA32}. By arguments similar to those above, it is easy to show that
   	 \begin{equation}\label{eqA33}
   	 \intrn (I_\mu\ast F(u_n-u))f^\prime(u_n) \phi\psi\dif x=\intrn(I_\mu\ast F(u_n-u)) \left[ f^\prime(u_n-u)+f^\prime(u)\right] \phi \psi \dif x+o_n(1)\|\phi\|\|\psi\|
   	 \end{equation}
   	 and 
   	 \begin{equation}\label{eqA34}
   	  \intrn (I_\mu\ast F(u))f^\prime(u_n) \phi\psi\dif x=\intrn(I_\mu\ast F(u)) \left[ f^\prime(u_n-u)+f^\prime(u)\right] \phi \psi \dif x+o_n(1)\|\phi\|\|\psi\|. 
   	 \end{equation}
   	 
   	 By $(f_1)$, there exist $\delta\in(0,1)$ and $C(\delta)>0$ such that $|f^\prime(t)|\leq 1$ whenever $|t|\leq\delta$ and  $|f^\prime(t)|\leq C(\delta)|t|^{\frac{\mu-N+4}{N-2}}$ whenever $|t|\geq\delta$.  Thus
	\begin{align}\label{eqA30}
	\intrn \left| f^\prime(u_n)\phi\psi\right| ^{\frac{2N}{N+\mu}}\dif x&\leq \int_{\left\lbrace x\in\r^N: |u_n(x)|\leq\delta \right\rbrace}|\psi\phi|^{\frac{2N}{N+\mu}}\dif x+C(\delta)\int_{\left\lbrace x\in\r^N: |u_n(x)|\geq\delta \right\rbrace}|u_n|^{\frac{\mu-N+4}{N-2}\frac{2N}{N+\mu}}|\psi\phi|^{\frac{2N}{N+\mu}}\dif x\nonumber\\
	&\leq \left( \intrn |\psi|^{\frac{4N}{N+\mu}}\dif x\right) ^{\frac{1}{2}}\left(\intrn |\phi|^{\frac{4N}{N+\mu}}\dif x \right)^{\frac{1}{2}}+C(\delta)\left( \intrn |u_n|^{\frac{2N}{N-2}} \dif x\right) ^{\frac{\mu-N+4}{N+\mu}}\left(\intrn |\phi\psi|^{\frac{N}{N-2}}\dif x \right)^{\frac{2N-4}{N+\mu}} \nonumber\\
	&\leq C\|\phi\|^{\frac{2N}{N+\mu}}\|\psi\|^{\frac{2N}{N+\mu}}+C(\delta)\left(\intrn |\phi|^{\frac{2N}{N-2}} \dif x \right)^{\frac{N-2}{N+\mu}}\left(\intrn |\psi|^{\frac{2N}{N-2}} \dif x \right)^{\frac{N-2}{N+\mu}} \nonumber\\
	&\leq C\|\phi\|^{\frac{2N}{N+\mu}}\|\psi\|^{\frac{2N}{N+\mu}},
	\end{align} 
	where $C=C(N,\mu,\delta)$ denotes a positive constant (independent of $n$). Combining Lemma \ref{lem1}, \eqref{eqA21} and \eqref{eqA30}, we have 
	\begin{align*}
	\left| \intrn \left[ I_\mu \ast \left( F(u_n)-F(u_n-u)-F(u)\right) \right]f^\prime(u_n)\phi\psi\dif x\right|& \leq C\left(\intrn \left| F(u_n)-F(u_n-u)-F(u) \right|^{\frac{2N}{N+\mu}}  \right)^{\frac{N+\mu}{2N}}\nonumber\\
	&\quad \cdot  \left( \intrn \left| f^\prime(u_n)\phi\psi\right| ^{\frac{2N}{N+\mu}}\dif x\right) ^{\frac{N+\mu}{2N}}\nonumber\\
	&\leq o_n(1)\|\phi\|\|\psi\|,
	\end{align*}
	where $o_n(1)\to0$ uniformly in $\phi,\psi\in C^\infty_0(\r^N)$ as $n\to\infty$. According to \eqref{eqA33} and \eqref{eqA34}, we have
	\begin{align*}
		\intrn\left[ I_\mu \ast F(u_n) \right]f^\prime(u_n)\phi\psi\dif x&= \intrn (I_\mu\ast F(u_n-u))f^\prime(u_n) \phi\psi\dif x+\intrn (I_\mu\ast F(u))f^\prime(u_n) \phi\psi\dif x+o_n(1)\|\phi\|\|\psi\|\nonumber\\
		&=\intrn(I_\mu\ast F(u_n-u)) f^\prime(u_n-u) \phi \psi \dif x+\intrn(I_\mu\ast F(u))  f^\prime(u) \phi \psi \dif x+o_n(1)\|\phi\|\|\psi\|\nonumber\\
		&\quad +\intrn(I_\mu\ast F(u_n-u)) f^\prime(u) \phi \psi \dif x+\intrn(I_\mu\ast F(u))  f^\prime(u_n-u) \phi \psi \dif x.
	\end{align*}
	Therefore, in order to obtain \eqref{eqA29}, it suffices to check
	\begin{equation}\label{eqA35}
	\intrn(I_\mu\ast F(u_n-u)) f^\prime(u) \phi \psi \dif x=o_n(1)\|\phi\|\|\psi\|,
	\end{equation}
	and 
	\begin{equation}\label{eqA36}
	\intrn(I_\mu\ast F(u))  f^\prime(u_n-u) \phi \psi \dif x=o_n(1)\|\phi\|\|\psi\|.
	\end{equation} 	
   	By $(f_1)$ and $(f_2)$, for each $\epsilon>0$, there exist $\delta\in(0,1)$ and $C_\epsilon>0$ such that $|f^\prime(t)|\leq \epsilon$ whenever $|t|\leq\delta$ and  $|f^\prime(t)|\leq C_{\epsilon}|t|^{\frac{\mu-N+4}{N-2}}$ whenever $|t|\geq\delta$. According to \eqref{eqA25} and H\"older's inequality, we have 
   	\begin{align*}
   	\left|\intrn (I_\mu\ast F(u_n-u))f^\prime(u)\phi\psi\dif x \right|&\leq \epsilon \int_{\{x\in\r^N: |u(x)|\leq\delta\}} (I_\mu\ast F(u_n-u))|\phi||\psi|\dif x\nonumber\\
   	&\quad +C_{\epsilon}\int_{\{x\in\r^N: |u(x)|\geq\delta\}} (I_\mu\ast F(u_n-u))|u|^{\frac{2+\mu}{N-2}}|u|^{-1}|\phi||\psi|\dif x\nonumber\\
   	&\leq \epsilon \|F(u_n-u)\|_{L^{\frac{2N}{N+\mu}}(\r^N)}\left(\int_{\{x\in\r^N: |u(x)|\leq\delta\}} |\psi\phi|^{\frac{2N}{N+\mu}}\dif x\right)^{\frac{N+\mu}{2N}}\nonumber\\
   	&\quad + \frac{C_{\epsilon}}{\delta}\left( \intrn\left| I_\mu\ast F(u_n-u)\right| ^{\frac{2N}{N+2}}|u|^{\frac{2+\mu}{N-2}\frac{2N}{N+2}}\dif x\right) ^{\frac{N+2}{2N}}\left(\intrn |\phi\psi|^{\frac{2N}{N-2}}\dif x \right) ^{\frac{N-2}{2N}}\nonumber\\
   	&\leq C\epsilon\left(\intrn |\phi|^{\frac{4N}{N+\mu}}\dif x \right)^{\frac{N+\mu}{4N}}\left(\intrn |\psi|^{\frac{4N}{N+\mu}}\dif x \right)^{\frac{N+\mu}{4N}}+C_\epsilon o_n(1) \nonumber\\
   	&\leq C\epsilon \|\phi\|\|\psi\|+C_\epsilon o_n(1).
   	\end{align*}
   	Thus
   	\begin{equation*}
   	\limsup_{n\to\infty}\dfrac{\left|\intrn (I_\mu\ast F(u_n-u))f^\prime(u)\phi\psi\dif x \right|}{\|\phi\|\|\psi\|}\leq C\epsilon 
   	\end{equation*}
   	for all $\phi, \psi\in C_0^\infty(\r^N)\setminus\{0\}$, where $C$ denotes a positive constant (independent of $\epsilon$). Letting $\epsilon\to0^+$, we obtain \eqref{eqA35}. Since the proof of \eqref{eqA27} is similar to that of \eqref{eqA36}, we omit it. The proof of the uniform continuity of $\mathrm{D}^2J$ on bounded subsets of $H^1(\r^N)$ is similar. 
   	
 
 \end{proof}

\bigskip


\noindent{\bf Acknowledgments:} The author thanks the anonymous reviewers for their valuable comments.

\noindent{\bf Research ethics:} Not applicable.	



\noindent{\bf Use of Large Language Models, AI and Machine Learning Tools:} None declared.

\noindent{\bf Conflict of interest:} 
The author states no conflict of interest.


\noindent{\bf Research funding:} 
Liu is supported by Early-Career Young Professional Science and Technology Talent Training Program in Jiangxi Province (NO. 20262BEJ730390) and Research Start-up Fund of Gannan Normal University (No. 415273).

\noindent{\bf Data availability:} 
All of the data for the research are included in the manuscript.


\end{document}